\documentclass[10pt,twoside]{article}
\usepackage[paperwidth=170mm,paperheight=240mm,inner=20mm,outer=24.53mm,
 top=21.4mm,bottom=27.15mm,headheight=12pt,headsep=12.4pt]{geometry}
\usepackage[T1]{fontenc}
\usepackage[utf8]{inputenc}
\usepackage{amsmath,amsthm}
\usepackage{tgtermes}
\usepackage{newtxmath}
\usepackage{xcolor,fancyhdr,enumitem,titlesec,cite}
\definecolor{link}{RGB}{0,103,143}
\usepackage[unicode,colorlinks,linkcolor=link,citecolor=link,urlcolor=link,
 hyperfootnotes=false,bookmarksnumbered=true,bookmarksopen=true,bookmarksopenlevel=1]{hyperref}
\hypersetup{pdftitle={Local gradient estimates and Liouville theorems for the m-Laplace equation with a product gradient term on Riemannian manifolds},pdfauthor={Zhihao Lu}}
\newif\ifbyline
\bylinetrue
\newcommand{\authorname}{Zhihao Lu}
\newcommand{\runningauthor}{\ifbyline Zhihao Lu\fi}
\ifbyline\else\hypersetup{pdfauthor={}}\fi
\newcommand{\authoraddress}{School of Mathematics and Statistics, Jiangsu Normal University, 101 Shanghai Road, Tongshan District, 221116 Xuzhou, China}
\newcommand{\authoremail}{zhihaolu@jsnu.edu.cn}
\newcommand{\shorttitle}{Local gradient estimates and Liouville theorems}
\titleformat{\section}{\fontsize{12}{14.6}\selectfont\bfseries}{\thesection.}{.55em}{}
\titleformat{\subsection}{\normalsize\bfseries}{\thesubsection.}{.55em}{}
\titlespacing*{\section}{0pt}{22pt plus 3pt minus 2pt}{11pt}
\titlespacing*{\subsection}{0pt}{14pt plus 2pt minus 1pt}{6.5pt}

\newtheoremstyle{result}{7pt plus 2pt minus 2pt}{7pt plus 2pt minus 2pt}{\itshape}{}{\bfseries}{.}{.38em}{}
\theoremstyle{result}
\newtheorem{theorem}{Theorem}[section]
\newtheorem{proposition}[theorem]{Proposition}
\newtheorem{lemma}[theorem]{Lemma}
\newtheorem{corollary}[theorem]{Corollary}
\newtheoremstyle{paragraphthm}{7pt plus 2pt minus 2pt}{7pt plus 2pt minus 2pt}{}{}{\bfseries}{.}{.38em}{}
\theoremstyle{paragraphthm}
\newtheorem{remark}[theorem]{Remark}

\numberwithin{equation}{section}
\setlist[enumerate]{leftmargin=2em,label=\textup{(\roman*)},topsep=4pt,itemsep=3pt,parsep=0pt}
\makeatletter
\renewcommand\@makefntext[1]{\noindent\@makefnmark#1}
\renewcommand\footnoterule{\kern-3pt\hrule width .5\columnwidth height .4pt\kern2.6pt}
\renewenvironment{thebibliography}[1]{%
 \section*{References}\phantomsection\addcontentsline{toc}{section}{References}%
 \fontsize{8.85}{10.36}\selectfont
 \list{\@biblabel{\@arabic\c@enumiv}}{\settowidth\labelwidth{\@biblabel{#1}}%
 \setlength{\labelsep}{5pt}\setlength{\leftmargin}{\labelwidth}\addtolength{\leftmargin}{\labelsep}%
 \setlength{\itemsep}{2.9pt plus .6pt minus .65pt}\setlength{\parsep}{0pt}%
 \setlength{\topsep}{0pt}\usecounter{enumiv}\let\p@enumiv\@empty\renewcommand\theenumiv{\@arabic\c@enumiv}}%
 \sloppy\rightskip=0pt plus 1.1em\relax\clubpenalty=10000\widowpenalty=10000}{\endlist}
\makeatother
\newcommand{\R}{\mathbb R}
\newcommand{\Ric}{\operatorname{Ric}}
\newcommand{\divg}{\operatorname{div}}
\newcommand{\tr}{\operatorname{tr}}
\newcommand{\dist}{\operatorname{dist}}
\newcommand{\loc}{\mathrm{loc}}
\newcommand{\dd}{\mathrm{d}}
\newcommand{\dv}{\dd v_g}
\newcommand{\Omr}{\mathcal R(u)}
\newcommand{\Lop}{\mathcal L}
\newcommand{\Q}{\mathcal Q}
\newcommand{\ip}[2]{\langle #1,#2\rangle}
\newcommand{\Bz}{\mathring B}
\newcommand{\ls}{\ell_{\mathrm c}}
\newcommand{\Astar}{A_*}
\newcommand{\cstar}{c_*}
\newcommand{\arX}[1]{\href{https://arxiv.org/abs/#1}{arXiv:#1}}
\newcommand{\step}[1]{\par\smallskip\noindent\textit{#1.}\enspace\ignorespaces}

\begin{document}
\thispagestyle{empty}
\setlength{\abovedisplayskip}{8pt plus 2pt minus 2pt}
\setlength{\belowdisplayskip}{8pt plus 2pt minus 2pt}
\setlength{\abovedisplayshortskip}{4pt plus 1pt}
\setlength{\belowdisplayshortskip}{6pt plus 1pt minus 2pt}
\vspace*{31.5pt}
\begingroup\centering
{\fontsize{14.4}{16.65}\selectfont\bfseries
Local gradient estimates and Liouville theorems\\
for the \(m\)-Laplace equation with a product\\
gradient term on Riemannian manifolds\par}
\vspace{11.5pt}
{\fontsize{12}{14}\selectfont\ifbyline\authorname\else Anonymous\fi\par}
\endgroup
\vspace{15pt}
\begingroup\fontsize{9}{10.62}\selectfont
\noindent\textbf{Abstract.}\enspace
We study positive \(C^1_{\loc}\) weak solutions of the quasilinear elliptic equation
\[
 \Delta_m u+u^p|\nabla u|^q=0
\]
on  complete Riemannian manifolds with Ricci curvature bounded below, where \(m>1\), \(p\in\R\) and \(q\ge0\). 
We derive the local gradient estimate in all cases: it holds for all $p\in\mathbb R$ when $q\ge m-1$; for $0\le q<m-1$, it is valid for all $p\in\mathbb R$ if $m\ge n$, and holds under the subcritical condition
\[
p+q-m+1<\frac{(m-1)(m-q)^2}{(n-m)(m-1-q)}
\]
if $1<m<n$.
 We also obtain a local Harnack inequality under the same curvature bound and a Liouville theorem when the Ricci curvature is nonnegative, which generalizes Wu--Yan--Zhu's sharp Liouville theorem in \cite[Theorem 1.1]{WYZ1}.
\par\endgroup
\begingroup
\renewcommand{\thefootnote}{}\footnotetext{\fontsize{8.4}{9.24}\selectfont
}
\endgroup

\section{Introduction}
\subsection{Background and results}
In this paper, we study the local and global properties of positive solutions to the following equation on a complete Riemannian manifold \((M^n,g)\), \(n\ge2\),
\begin{equation}\label{eq:main}
 \Delta_m u+u^p|\nabla u|^q=0,\qquad x\in\Omega\subset M^n,
\end{equation}
where \(m>1\), \(p\in\R\), \(q\ge0\) and
\[
 \Delta_m u=\divg\big(|\nabla u|^{m-2}\nabla u\big).
\]
In particular, when \(m=2\), \eqref{eq:main} reduces to the semilinear elliptic equation with a product gradient term. When \(q=0\), the gradient factor is identically one, also at critical points. We use the same convention for \(H^{q/2}\) below.

There is a simple difference between the cases \(q=0\) and \(q>0\). In the latter case, each positive constant is a solution to \eqref{eq:main}. Thus, even on a fixed ball, one cannot expect a universal upper bound for \(u\). On the other hand, dividing the equation by \(u^{m-1}\) and setting \(f=\log u\), we derive
\begin{equation}\label{eq:logintro}
 -\Delta_m f=(m-1)|\nabla f|^m+u^{p-m+1}|\nabla u|^q .
\end{equation}
Both terms on the right hand side vanish for constant solutions when \(q>0\). It is natural to ask for which indices they admit simultaneous upper bounds independent of the particular solution. We shall also study the estimate obtained by dividing the second term by \(|\nabla f|^{m-1}\) on the regular set of \(u\).

Before stating our main results, we briefly review the literature on \eqref{eq:main}. We first recall the two special cases in which one of the exponents \(p,q\) is zero.

For \(q=0\) and \(m=2\), Gidas and Spruck \cite{GS} proved that there is no positive classical solution in \(\R^n\) if \(n\ge3\) and \(1<p<(n+2)/(n-2)\). See also the formulation in Serrin and Zou \cite[Theorem 1]{SZ}, where the power of the solution is written as \(p-1\). The integral method of Gidas and Spruck has played an important role in the study of the subcritical problem. For symmetry and classification of solutions at the critical exponent, we refer to Gidas--Ni--Nirenberg \cite{GNN}, Chen--Li \cite{CL} and Li--Zhang \cite{LiZ}. For the \(m\)-Laplace equation, the Sobolev exponent is
\[
 m^*=\frac{nm}{n-m}\qquad (1<m<n).
\]
In particular, Serrin and Zou \cite[Corollary II\textup{(ii)}]{SZ} proved that, for \(1<m<n\) and \(p>0\) in our notation, the equation \(-\Delta_m u=u^p\) admits a positive entire solution in \(\R^n\) if and only if \(p\ge m^*-1\). They also obtained universal estimates for local solutions.

On Riemannian manifolds, two basic results are the Liouville theorem of Yau \cite{Yau} and the local logarithmic gradient estimate of Cheng and Yau \cite{CY} for positive harmonic functions. For positive \(m\)-harmonic functions, Wang and Zhang \cite[Theorem 1.1]{WZ} obtained the logarithmic gradient estimate by Moser iteration on complete manifolds with Ricci curvature bounded from below. Concerning subcritical semilinear equations, we refer to Li \cite{Li}, Lu \cite{LuSem,LuAnn,LuHar} and Wu \cite{Wu}. In the case \(m=2\), the estimate in \cite{LuSem} bounds \(|\nabla\log u|^2+u^{p-1}\) throughout the subcritical range. Thus the bound for \(u^{p-1}\) gives an upper bound for \(u\) when \(p>1\) and a lower bound when \(p<1\). See also \cite{LuRCD} for estimates on metric measure spaces.

For general \(m>1\), let us continue to assume \(q=0\). Here the subcritical range means \(p<m^*-1\) when \(m<n\), and \(p\in\R\) when \(m\ge n\). He, Sun and Wang \cite[Theorem 2.1]{HSW} proved the nonexistence of positive entire weak solutions in this range on complete manifolds with nonnegative Ricci curvature. For the local problem on a complete manifold with a global lower bound for the Ricci curvature, Sun, Wang and Zhang \cite[Theorem 1.4]{LSWZ} estimated \(u^{p-m+1}\) on \(B(x_0,R)\) for solutions on \(B(x_0,3R)\) when \(1<m<n\) and \(m-1<p<m^*-1\). Their Theorem 1.6 and Corollary 1.12 give, respectively, estimates for \(|\nabla\log u|\) and \(u^{p-m+1}\) in the full subcritical range, for solutions on \(B(x_0,17R)\). In the present paper the same coefficient inequality will apply to \(q=0\) and \(0<q<m-1\). Only the last step in estimating the second term of \eqref{eq:logintro} requires a separate argument when \(q=0\).

For \(p=0\), equation \eqref{eq:main} becomes the Hamilton--Jacobi equation. We refer to Lions \cite{Lions80,Lions} for the early work on quasilinear elliptic equations with gradient terms. In comparing the two signs of the gradient term, notice that \(v=-u\) satisfies
\[
 -\Delta_m v+|\nabla v|^q=0 .
\]
For this equation Bidaut-Véron, García-Huidobro and Véron \cite[Proposition 2.1]{BGV14} obtained, for \(1<m\le n\) and \(q>m-1\), the estimate
\[
 |\nabla v(x)|\le C(n,m,q)\dist(x,\partial\Omega)^{-1/(q-m+1)}
\]
in a proper Euclidean domain. Their estimate applies to signed solutions and hence to \(v=-u\). When \(m=2\) the exponent of the distance is \(-1/(q-1)\). Han, He and Wang \cite{HHWang} studied gradient estimates for the same equation on complete Riemannian manifolds by Nash--Moser iteration.
In the subelliptic setting, we studied classical solutions of the Hamilton--Jacobi equation
\[
 \Delta_b v=|\nabla_b v|^q,\qquad q>1,
\]
on complete Sasakian manifolds in \cite{LuSas}. Here \(\Delta_b\) and \(\nabla_b\) denote the sub-Laplacian and the horizontal gradient, respectively. 

We now turn to the product of the two powers in \eqref{eq:main}. For simplicity, put
\begin{equation}\label{eq:ell}
 \ell=p+q-m+1,\qquad \mu=m-q,\qquad \rho=m-1-q.
\end{equation}
For \(m=2\), \(n\ge3\), \(p\ge0\) and \(0\le q<1\), Bidaut-Véron--García-Huidobro--Véron \cite[Theorem D]{BGV19} proved that there is a nonconstant positive radial entire solution in \(\R^n\) if and only if
\begin{equation}\label{eq:semithreshold}
 p+q-1\ge \frac{(2-q)^2}{(n-2)(1-q)}.
\end{equation}
Indeed, multiplying by \(n-2\) and rearranging, we get their condition \(p(n-2)+q(n-1)\ge n+(2-q)/(1-q)\). For \(0\le q<2\), their Theorem B gives a local gradient estimate for a power of the solution under additional inequalities on \(p,q\). Their Theorem C gives a Liouville theorem by the integral Bernstein method under a polynomial inequality in \(p,q\). In the introduction of \cite{BV}, Bidaut-Véron asked whether, for \(p>0\), the Liouville theorem holds below the radial threshold for \(0<q<1\), and for every \(1\le q<2\).

For \(n\ge3\), Ma and Wu \cite[Theorem 1.3]{MW} proved constancy of positive entire solutions when
\[
 p\ge0,\qquad 0\le q\le\frac1{n-1},\qquad
 0<p+q-1<\frac{(2-q)^2}{(n-2)(1-q)} .
\]
In \cite[Theorem 1.1\textup{(3)}]{LuGlobal} we obtained the Liouville theorem for \(p\in\R\) and \(0\le q\le 1-1/\sqrt{n-1}\) below the same threshold, using an identity for the squared logarithmic gradient with two parameters.

Dou, Shi, Wu and Zhu \cite{DSWZ} considered the equation \(-\Delta u=h(u)|\nabla u|^q\) on complete, connected, noncompact manifolds with nonnegative Ricci curvature. At equality in \eqref{eq:semithreshold}, with \(h(u)=u^p\), their Theorem 1.8 concerns \(n\in\{3,4,5\}\) and \(0<q<1/(n-1)\). If a positive \(C^3\) solution is nonconstant, the manifold is isometric to \(\R^n\) and the solution belongs to the explicit radial family up to translation. Liang and Zhang \cite{LiangProd} used a linear operator with a first order term to derive local estimates and Liouville theorems for the product equation in Euclidean domains.

For the \(m\)-Laplace equation, Chang, Hu and Zhang \cite{CHZ} studied both the Liouville problem and existence for Dirichlet problems. Their Bernstein argument for the product equation treats \(p\ge0\), \(0\le q<m\) and \(\ell>0\) under further restrictions on the exponents. Here we have interchanged their \(p\) and \(q\). Chang and Zhang \cite{CZ} obtained a priori bounds and existence results for nonlinearities depending on \(x,u,\nabla u\). Ching and Cîrstea \cite{CC} studied gradient estimates for a weighted equation in a punctured domain. For the equation with the sum of a power of the solution and a power of its gradient, see Bidaut-Véron--García-Huidobro--Véron \cite{BGV20}, Filippucci, Sun and Zheng \cite{FSZ}, and Liang and Zhang \cite{LiangSum}. In the product case the quotient of the two terms in \eqref{eq:logintro} is a single monomial. This fact will be used repeatedly below.

For \(m=2\), \(p>0\) and \(q\ge2\), Filippucci, Pucci and Souplet \cite[Theorem 1.1]{FPS} proved that every bounded positive classical solution in \(\R^n\) is constant. Bidaut-Véron \cite[Theorem 1.1]{BV} removed the boundedness assumption and treated \(1<m<n\), \(p\ge0\) and \(q\ge m\). For \(q>m\), Lu and Zhu \cite[Theorem 1.4 and Corollary 1.5]{LuZhu} proved constancy in \(\R^n\) for all \(m>1\) and \(p\in\R\). Their result applies more generally to \(h(u)|\nabla u|^q\) under conditions on the first two derivatives of \(h\).

In the case \(h(u)=e^u\) and \(q>m\), Corollary 1.5 of \cite{LuZhu} assumes that the positive solution is bounded. In Remark 1.6\textup{(B)} of the same paper Lu and Zhu asked whether this assumption could be removed. Sun, Wang and Zhang \cite[Theorem 1.1]{YSWZ} answered this question on complete, connected, noncompact manifolds with nonnegative Ricci curvature. For every \(m>1\) they excluded nonconstant positive \(C^1\) weak solutions for all real \(q\), with the interpretation of the singular factor specified there when \(q<0\). For \(q>m\) they obtained boundedness by a local gradient estimate and Nash--Moser iteration. For \(m-1<q<m\) they used an auxiliary function and a divergence inequality.

Let us return to \eqref{eq:main} in \(\R^n\) with \(1<m<n\). Wu, Yan and Zhu \cite[Theorem 1.1]{WYZ1} proved constancy of positive \(C^1_{\loc}\) weak solutions in the following two cases. For \(0<q<m-1\) they assume
\begin{equation}\label{eq:threshold}
 \ell<\ls:=\frac{(m-1)(m-q)^2}{(n-m)(m-1-q)} .
\end{equation}
For \(m-1\le q<m\) they allow every \(p\in\R\). In the proof of Theorem 1.1 they reduce the estimate at a local maximum to an inequality in one variable and use the lower bound at infinity for a positive \(m\)-superharmonic function. For \(q=m\) an increasing change of the dependent variable gives the result. For \(q>m\) it follows from \cite{LuZhu}. Combining these cases, the corollary following Theorem 1.1 in \cite{WYZ1} gives constancy for every \(q\ge m-1\) and every \(p\in\R\). For \(m=2\) and \(n\ge3\) this settles the two questions of Bidaut-Véron mentioned above. For \(0<q<m-1\), the equality \(\ell=\ls\) is equivalent to
\[
 p=\frac{m-q}{n-m}\left(n+\frac q{m-1-q}\right)-1.
\]
At this exponent, Wu, Yan and Zhu \cite[Theorem 1.1]{WYZ2} proved that a positive locally bounded weak solution is either constant or a member of an explicit radial family up to translation and dilation.

The corresponding differential inequality
\[
 -\Delta_m u\ge u^p|\nabla u|^q
\]
has also received much attention. For Liouville principles under volume growth conditions on complete noncompact manifolds, we refer to Qin, Sun and Xiao \cite{QSX}, Sun and Xu \cite{SX} and to Sun, Xiao and Xu \cite{SXX}. 

We now return to the local problem. The relation between Liouville theorems and universal estimates goes back, in particular, to the work of Gidas and Spruck \cite{GSbound}. The doubling and rescaling argument of Poláčik, Quittner and Souplet \cite{PQS1} is very important in this respect. See also \cite{PQS2,QSbook} for parabolic problems and \cite{Souplet,QS} for problems without scale invariance. For \(q>0\), a difficulty in applying this argument to \eqref{eq:main} is that a limiting solution can be a positive constant. For this range of \(q\), the following estimate on a proper domain \(\Omega\subsetneq\R^n\) was obtained under a weak Liouville hypothesis by Lu and Zhu \cite[Theorem 1.7]{LuZhu}.
\begin{equation}\label{eq:oldloc}
 \left(\frac{|\nabla u|^m}{u^m}+u^{p-m+1}|\nabla u|^q\right)(x)
 \le \frac{C(n,m,p,q)}{\dist(x,\partial\Omega)^m},\qquad x\in\Omega .
\end{equation}
More precisely, by \cite[formula \textup{(1.5)}]{LuZhu}, one only needs constancy of those positive entire solutions for which
\[
 |\nabla\log u|\le1,\qquad u^{p-m+1}|\nabla u|^q\le1
 \quad\text{in }\R^n .
\]
This is automatic if every positive entire solution is constant. Hence \cite{LuZhu,WYZ1} together already yield \eqref{eq:oldloc} in the above ranges for \(1<m<n\) and \(q>0\).

Under Ricci curvature bounded below setting, He, Hu and Wang \cite{HHW} obtained the logarithmic gradient estimate by Nash--Moser iteration. For the positive coefficient in \eqref{eq:main}, their condition reads
\begin{equation}\label{eq:hhw}
 p+q<\frac{n+3}{n-1}(m-1),\qquad\text{or equivalently}\qquad
 \ell<\frac{4(m-1)}{n-1}.
\end{equation}
Guo and Zhang studied the elliptic doubly nonlinear diffusion equation on complete Riemannian manifolds in \cite{GZ0}. In the presence of a product gradient term, their estimate in \cite[Theorem 1.1]{GZ} reduces to the same range \eqref{eq:hhw} when the diffusion is \(\Delta_m u\) and the coefficient of the source is positive.

A question arises naturally. Can one derive the analogue of \eqref{eq:oldloc} on manifolds with Ricci curvature bounded below? This can give a new proof of Wu--Yan--Zhu's optimal Liouville theorem.  The following two theorems complete answer the question.

For \(1<m<n\) we use the expression for \(\ls\) in \eqref{eq:threshold} also at \(q=0\). We say that \((m,p,q)\) satisfies \(\mathrm{(H)}\) if it belongs to one of the following three ranges.
\begin{equation}\label{eq:range}
 \begin{array}{ll}
 \mathrm{(i)} & q\ge m-1,\quad p\in\R,\\
 \mathrm{(ii)} & 0\le q<m-1,\quad m\ge n,\quad p\in\R,\\
 \mathrm{(iii)}& 0\le q<m-1,\quad 1<m<n,\quad \ell<\ls .
 \end{array}
\end{equation}
Throughout this paper, a solution is a positive \(C^1_{\loc}\) weak solution in the sense of Subsection~\ref{sub:regular}. For \(R>0\) and \(K\ge0\), write \(\Theta_R=R^{-1}+\sqrt K\).

\begin{theorem}\label{th:main}
Let \((M^n,g)\) be a complete Riemannian manifold with \(\Ric\ge-Kg\), where \(K\ge0\). Suppose that \(u\) is a solution to \eqref{eq:main} on \(B(x_0,2R)\) and that \(\mathrm{(H)}\) holds. Then
\begin{equation}\label{eq:mainest}
 \sup_{B(x_0,R)}
 \left(\frac{|\nabla u|^m}{u^m}+u^{p-m+1}|\nabla u|^q\right)
 \le C(n,m,p,q)\Theta_R^m .
\end{equation}

\end{theorem}

\begin{theorem}\label{th:strong}
Under the geometric assumptions of Theorem~\ref{th:main}, let \(q>m-1\), \(p\in\R\) and let \(u\) be a solution to \eqref{eq:main} on \(B(x_0,2R)\). Then
\begin{equation}\label{eq:strong}
 \sup_{B(x_0,R)}
 \left(\frac{|\nabla u|}{u}+u^p|\nabla u|^{q-m+1}\right)
 \le C(n,m,p,q)\Theta_R .
\end{equation}
\end{theorem}

\begin{remark}\label{rem:edge}
For \(q>m-1\) we have
\[
 u^{p-m+1}|\nabla u|^q
 =|\nabla\log u|^{m-1}u^p|\nabla u|^{q-m+1},
\]
including at a zero of the gradient. Thus \eqref{eq:strong} bounds the right hand side by \(C\Theta_R^m\), and Theorem~\ref{th:strong} implies Theorem~\ref{th:main} in this range. 
\end{remark}

\begin{corollary}\label{cor:man}
Assume \(\mathrm{(H)}\) and let \((M^n,g)\) be a complete Riemannian manifold with \(\Ric\ge0\). Then every entire solution of \eqref{eq:main} is constant if \(q>0\), and no positive entire solution exists if \(q=0\). Under the local assumptions of Theorem~\ref{th:main} we have
\begin{equation}\label{eq:harnack}
 \sup_{B(x_0,R)}u\le
 \exp\big(C(n,m,p,q)(1+\sqrt K R)\big)\inf_{B(x_0,R)}u .
\end{equation}
\end{corollary}

\subsection{Main idea of the proof}
 Let \(f=\log u\), \(H=|\nabla f|^2\), and put, on the regular set,
\[
 a=m-1,\quad d=\frac{a}{n-1},\quad
 z=\frac{1}{a}u^\ell H^{-\mu/2},\quad t=\frac12\log H.
\]
By \eqref{eq:logintro} the two quantities to be estimated in Theorem~\ref{th:main} are \(H^{m/2}\) and \(azH^{m/2}\). Thus for \(q>0\), the problem amounts to estimating \(H(1+z)^{2/m}\) and, when \(q>m-1\), \(H(1+z)^2\), respectively. At \(q=0\) we estimate \(H\) first and then use the weak equation to bound the other term.

In studying the Lane--Emden equation it is useful to apply the Bochner formula to a power of the solution and to keep track of the trace-free part of the Hessian. For related work on conformal transformations, rigidity and integral identities, see Obata \cite{Ob}, Bidaut-Véron--Véron \cite{BVV}, Gidas--Spruck \cite{GS} and Serrin--Zou \cite{SZ}. For the product term, we retain the trace-free part of the restriction of \(\nabla^2 f\) to the tangent space of a regular level set of \(f\). The component of \(\nabla^2 f\) in the direction of the gradient is treated separately.

To see the role of this component, consider an auxiliary function
\[
 F=H\exp(\phi(s)),\qquad s=\log z .
\]
Provided \(2-\mu\dot\phi>0\), at a critical point of \(F\) where \(H>0\), one has \(\nabla t=y\nabla f\), where \(y=-\ell\dot\phi/(2-\mu\dot\phi)\) and the dot denotes differentiation with respect to \(s\). The leading coefficient in the differential inequality for \(\log F\) is
\begin{equation}\label{eq:Qintro}
 \Q=d(1+z+y)^2-y^2-y+\rho zy-\ell z-(\ell-\mu y)\dot y .
\end{equation}
For \(y\equiv0\), we have
\[
 \frac{\Q}{(1+z)^2}=d-\frac{\ell z}{(1+z)^2},\qquad
 \inf_{z>0}\frac{\Q}{(1+z)^2}=d-\frac{\max\{\ell,0\}}4 .
\]
Indeed, \(z/(1+z)^2\) has maximum \(1/4\) at \(z=1\) and tends to zero at both ends. Thus the uniform lower bound \(\Q\ge c(1+z)^2\) with \(c>0\) holds for this choice precisely under \eqref{eq:hhw}. At \(\ell=4d\) we already have \(\Q=0\) at \(z=1\).

For \(q\le m\) and \(\ell>0\), we first choose \(y=A-cz\) on an intermediate interval of \(z\). To make all three coefficients of the resulting quadratic polynomial positive, it is convenient to choose \(A\) and \(c/(1-c)\). When \(1<m<n\) and \(0\le q<m-1\), the choice of these two parameters will depend on the difference \(\ls-\ell\). We then modify the affine function near \(z=0\) and \(z=\infty\). On these two intervals the middle coefficient may change sign. The constant and quadratic coefficients allow us to control the additional derivative of the cut-off.

For \(q>m\), the sign of \(\mu\) changes. For \(\ell>0\), the choice \(y=-z\) gives \(\Q=d+z\), while the denominator \(\ell-\mu y=\ell-(q-m)z\) vanishes at a finite value of \(z\). We stop the affine function before this value and continue it by a constant. Writing \(k=-y\) and \(w=\ell-(q-m)k\), we arrange that \(0<w<\min\{1,k\}\) throughout the smoothing interval. This gives a uniform positive lower bound for \(\Q/(1+z)^2\). A final modification of \(\dot\phi\) for large \(z\) yields the different powers of \(1+z\) in Theorems~\ref{th:main} and~\ref{th:strong}.

There is one further difficulty in passing from the Laplacian to the \(m\)-Laplacian. The second order part of the linearized operator applied to a radial cut-off involves a directional second derivative of the distance. The Laplacian comparison theorem under a Ricci curvature lower bound controls the trace. To overcome this difficulty, we keep the differential identity in divergence form and estimate the error away from a critical point of \(F\) by a multiple of \(|\nabla\log F|^2\) and a small part of the leading term. After taking a power and a positive part, we obtain a weak differential inequality on the whole ball. In this step one only needs first derivatives of the spatial cut-off.

\subsection{Notation and organization}
We denote by \(B(x,r)\) the open geodesic ball with center \(x\) and radius \(r\). Throughout the paper \(M^n\) is a n-dimensional Riemannian manifold. The gradient, Hessian and Laplacian are denoted by \(\nabla\), \(\nabla^2\) and \(\Delta=\divg\nabla\), respectively. We use \(C,c\) for positive constants depending only on \(n,m,p,q\), unless otherwise stated. Their values may change from line to line. We write \(U\asymp V\) if \(cV\le U\le CV\).

The rest of this paper is organized as follows.
\begin{list}{}{\setlength{\leftmargin}{15pt}\setlength{\labelwidth}{13pt}\setlength{\labelsep}{2pt}\setlength{\itemsep}{3pt}\setlength{\parsep}{0pt}}
\item[\S\ref{sec:id}] We derive a differential identity for the logarithmic gradient and reduce the two local estimates to an inequality in one variable.
\item[\S\ref{sec:prof}] We construct the auxiliary functions and give the algebraic computations for the leading coefficients.
\item[\S\ref{sec:iteration}] We prove a local estimate for a divergence inequality and complete the proofs of Theorems~\ref{th:main} and~\ref{th:strong}.
\item[\S\ref{sec:applications}] We give a direct Bernstein proof for \(m=2\) and study the case \(q=m\).
\end{list}

\section{Preliminary}\label{sec:id}
\subsection{Regularity and logarithmic variables}\label{sub:regular}
Let \(\Omega\) be a domain in \(M^n\). By a positive weak solution of \eqref{eq:main} in the class \(C^1_{\loc}(\Omega)\) we mean a function \(u>0\) in this class such that
\begin{equation}\label{eq:weak}
 \int_\Omega|\nabla u|^{m-2}\ip{\nabla u}{\nabla\eta}\,\dv
 =\int_\Omega u^p|\nabla u|^q\eta\,\dv
\end{equation}
for any \(\eta\in C^\infty_0(\Omega)\). At a zero of the gradient we put \(|\nabla u|^{m-2}\nabla u=0\), also when \(1<m<2\). The \(C^1\) assumption is part of the hypotheses of our results. In particular we do not require a regularity assertion for arbitrary weak solutions with supercritical growth in the gradient. For the regularity theory of quasilinear elliptic equations, we refer to DiBenedetto \cite{DiB}, Tolksdorf \cite{Tol} and Malý--Ziemer \cite{MZ}.

Put \(f=\log u\) and \(a=m-1\). Both the flux and the source in \eqref{eq:weak} are bounded on compact subsets. Thus \eqref{eq:weak} extends by approximation to \(W^{1,1}\) test functions compactly supported in \(\Omega\). In particular, we may test with \(u^{-a}\eta\). In fact \(u\) has a positive lower bound on the support of \(\eta\), and
\[
 |\nabla u|^{m-2}\nabla u=u^a|\nabla f|^{m-2}\nabla f,\qquad
 \nabla(u^{-a}\eta)=u^{-a}(\nabla\eta-a\eta\nabla f).
\]
Consequently, on the whole domain,
\begin{equation}\label{eq:weaklog}
 \int_\Omega |\nabla f|^{m-2}\ip{\nabla f}{\nabla\eta}\,\dv
 =\int_\Omega\big(aH^{m/2}+u^\ell H^{q/2}\big)\eta\,\dv ,
\end{equation}
where \(H=|\nabla f|^2\). In particular \eqref{eq:logintro} holds in the weak sense across the critical set.

For the pointwise computations below, we restrict ourselves to the open set
\[
 \Omr=\{x\in\Omega:|\nabla u|(x)>0\}.
\]
We explain why \(u\) is smooth there. On a sufficiently small coordinate ball about a given point of \(\Omr\) the quantities \(u,|\nabla u|\) have positive upper and lower bounds. The flux in the local divergence equation is smooth in \(x,\xi\) for \(\xi\ne0\). Its derivative in \(\xi\), apart from the coordinate volume density and the identification by the metric, is
\[
 |\xi|^{m-2}\left(I+(m-2)\frac{\xi\otimes\xi}{|\xi|^2}\right).
\]
Its eigenvalues are \(|\xi|^{m-2}\) and \(a|\xi|^{m-2}\). By continuity we may shrink the ball so that even the segments joining two nearby coordinate gradients stay in a fixed compact set away from zero. In these coordinates write the equation as
\[
 -\partial_i A^i(x,Du)=B(x,u,Du),
\]
where \(D\) is the coordinate gradient and the volume density is included in \(A^i,B\). We give the regularity argument in order to specify exactly where ellipticity is needed. Set \(b(x)=B(x,u(x),Du(x))\). This function is locally bounded. For a fixed coordinate direction \(e_j\), define
\[
 w_h(x)=\frac{u(x+he_j)-u(x)}h,\qquad
 b_h(x)=\int_0^1 b(x+\theta h e_j)\,\dd\theta .
\]
On a smaller ball, the difference quotient of \(b\) equals \(\partial_j b_h\) in distributions. This follows at once by translating the test function. Applying the mean value formula to the flux, we get
\[
 -\partial_i(a_h^{ik}\partial_k w_h)
       =\partial_i(E_h^i+\delta_{ij}b_h).
\]
In this formula \(i,k\) are summed and \(j\) is fixed. The coefficients \(a_h^{ik}\) and \(E_h^i\) are the averages of \(A^i_{\xi_k}\) and \(A^i_{x_j}\), respectively, along the segment joining \((x,Du(x))\) and \((x+he_j,Du(x+he_j))\). By our choice of ball, \((a_h^{ik})\) is uniformly elliptic and bounded, while \(w_h,E_h^i,b_h\) are bounded independently of small \(h\).

The interior energy and Hölder estimates for linear divergence equations bound \(w_h\) locally in \(W^{1,2}\) and \(C^\alpha\) for some \(\alpha>0\) independent of \(h\). As \(h\to0\), \(w_h\to\partial_j u\) locally uniformly and the coefficients and data converge locally uniformly. Taking a weakly converging subsequence in \(W^{1,2}\) gives \(u\in C^{1,\alpha}_{\loc}\) on the smaller ball and
\[
 -\partial_i\big(A^i_{\xi_k}(x,Du)\partial_k\partial_j u\big)
   =\partial_i\big(A^i_{x_j}(x,Du)+\delta_{ij}b\big).
\]
The coefficient matrix on the left and the vector field on the right are now Hölder continuous. The interior Schauder estimate in divergence form gives \(\partial_j u\in C^{1,\alpha}_{\loc}\). Iteration gives smoothness. See \cite[Chapters 6 and 8]{GT}. The ellipticity constants used in this paragraph are local to the coordinate ball and will not enter any of our estimates.

Recall \eqref{eq:ell}. On \(\Omr\), we define
\begin{equation}\label{eq:vars}
 \begin{split}
 H&=|\nabla f|^2,\qquad L=u^\ell H^{q/2},\qquad
 z=\frac L{aH^{m/2}}=\frac{1}{a}u^{p+1}|\nabla u|^{q-m},\\
 X&=1+z,\qquad t=\tfrac12\log H,\qquad
 s=\log z=\ell f-\mu t-\log a.
 \end{split}
\end{equation}
It follows from \eqref{eq:weaklog} and \eqref{eq:vars} that
\begin{align}
 \Delta_m f&=-aH^{m/2}X,\qquad \nabla z=z(\ell\nabla f-\mu\nabla t),\label{eq:divf}\\
 \nabla\Delta_m f&=-aH^{m/2}\big[(m+qz)\nabla t+\ell z\nabla f\big].\label{eq:derivf}
\end{align}
Indeed, \(\nabla H=2H\nabla t\) and \(mX-\mu z=m+qz\).

\subsection{An identity in divergence form}
At a point of \(\Omr\) we choose an orthonormal frame such that \(e_1=e=\nabla f/\sqrt H\). For simplicity we identify vectors and covectors by the metric. Put
\begin{equation}\label{eq:operator}
 \mathcal A=I+(m-2)e\otimes e,\qquad
 \Lop \psi=\divg(\mathcal A\nabla\psi).
\end{equation}
We have
\begin{equation}\label{eq:elliptic}
 \min\{1,a\}|\xi|^2\le\ip{\mathcal A\xi}{\xi}
 \le\max\{1,a\}|\xi|^2 .
\end{equation}
The linearization of \(\Delta_m\) at \(f\) is \(\divg(H^{(m-2)/2}\mathcal A\nabla\cdot)\). The operator in \eqref{eq:operator} will be convenient since it has the uniform bounds \eqref{eq:elliptic}. When removing the factor \(H^{(m-2)/2}\) from the divergence, its derivative must be taken into consideration.

We write the matrix of the normalized Hessian in the above frame as
\begin{equation}\label{eq:block}
 \frac{\nabla^2 f}{H}=
 \begin{pmatrix}h&v^{\rm T}\\v&B\end{pmatrix},\qquad
 \Bz=B-\frac{\tr B}{n-1}I_{n-1}.
\end{equation}
Here \(v\) has \(n-1\) components. Notice that
\[
 \frac{\nabla t}{\sqrt H}=(h,v),\qquad
 \frac{\Delta_m f}{H^{m/2}}=ah+\tr B.
\]
The first equality follows from \(H_i=2\sum_j f_{ij}f_j\). For the second, expand \(\Delta_m f=H^{(m-2)/2}(\Delta f+(m-2)f_{11})\). By \eqref{eq:divf}, the second equality gives
\begin{equation}\label{eq:trace}
 \tr B=-a(X+h),\qquad
 \frac{\Lop f}{aH}=\frac{\Delta f}{H}=-aX-(a-1)h .
\end{equation}
For the last equality, we have used \(\mathcal A\nabla f=a\nabla f\) on \(\Omr\).

\begin{lemma}\label{lem:t}
Let \(u\) be a solution of \eqref{eq:main}. With the notation in \eqref{eq:vars}--\eqref{eq:block}, the following identity holds on \(\Omr\),
\begin{equation}\label{eq:boch}
 \frac{\Lop t}{aH}=d(X+h)^2-ah^2-(m+qz)h-\ell z
 +\frac{|\Bz|^2}{a}+\frac{\Ric(e,e)}{aH},
 \qquad d=\frac a{n-1}.
\end{equation}
\end{lemma}

\begin{proof}
Put \(P=\sqrt H\) and \(f_{ee}=\nabla^2 f(e,e)\). In this proof \(e=\nabla f/P\) is a smooth vector field on \(\Omr\). In particular, \(e(f_{ee})\) differentiates both occurrences of \(e\) in \(f_{ee}\). We shall compute the two terms of
\[
 \Lop t=\Delta t+(m-2)\divg\big(e(t)e\big)
\]
separately. This also gives a direct way of keeping track of the derivatives of the coefficients of \(\Lop\). For related identities involving the linearization of the \(m\)-Laplacian, see Valtorta \cite{Val} and Lu--Zhu \cite{LuZhu}.

Since \(t=\tfrac12\log H\), the Bochner formula gives
\begin{align*}
 \Delta t
 &=\frac{|\nabla^2 f|^2}{H}+\frac{e(\Delta f)}{P}
     +\Ric(e,e)-2|\nabla t|^2\\
 &=\frac{e(\Delta f)}{P}+H\big(|B|^2-h^2\big)+\Ric(e,e).
\end{align*}
Indeed, \(|\nabla^2 f|^2/H^2=h^2+2|v|^2+|B|^2\), while
\(|\nabla t|^2/H=h^2+|v|^2\). We use the convention for which the unit sphere has positive Ricci curvature.

For the second term, we have
\[
 e(P)=f_{ee},\qquad e(t)=\frac{f_{ee}}P=Ph,\qquad
 \divg e=\frac{\Delta f-f_{ee}}P=P\tr B.
\]
Consequently,
\[
 \divg\big(e(t)e\big)
 =e\big(e(t)\big)+e(t)\divg e
 =\frac{e(f_{ee})}{P}-Hh^2+Hh\tr B.
\]
Here \(e(e(t))\) denotes the derivative of the scalar function \(e(t)\) along \(e\). In terms of the Hessian it equals
\(\nabla^2t(e,e)+\ip{\nabla_e e}{\nabla t}\), with
\(\nabla_e e=\nabla t-e(t)e\) and \(\ip{\nabla_e e}{\nabla t}=H|v|^2\).
Adding the two identities yields
\begin{equation}\label{eq:unweighted}
 \begin{split}
 \Lop t
 &=P^{-1}e\big(\Delta f+(m-2)f_{ee}\big)+\Ric(e,e)\\
 &\quad+H\big\{|B|^2-ah^2+(m-2)h\tr B\big\}.
 \end{split}
\end{equation}

By \eqref{eq:divf}, \(\Delta f+(m-2)f_{ee}=P^{2-m}\Delta_m f=-aHX\).
Using \(e(H)=2PHh\) and \(e(z)=Pz(\ell-\mu h)\), we obtain
\[
 P^{-1}e(-aHX)=-aH\big[(2X-\mu z)h+\ell z\big].
\]
Equivalently, one can apply \eqref{eq:derivf} and differentiate the factor \(P^{2-m}\). Now \(\tr B=-a(X+h)\) and
\[
 |B|^2=|\Bz|^2+\frac{a^2}{n-1}(X+h)^2 .
\]
Thus, apart from the square coming from the trace, the coefficient of \(h^2\) in \(\Lop t/H\) is \(-a-a(m-2)=-a^2\). The linear term is
\(-a(mX-\mu z)h=-a(m+qz)h\). Substitution in \eqref{eq:unweighted} and division by \(aH\) give \eqref{eq:boch}.
\end{proof}

\subsection{The equation for the auxiliary function}
Let \(\phi\in C^2(\R)\). Define on \(\Omr\)
\begin{equation}\label{eq:F}
 F=H\exp(\phi(s)),\qquad G=\log F=2t+\phi(s).
\end{equation}
As before, the dot denotes differentiation in \(s\), so that \(\dot z=z\). We use the notation
\begin{equation}\label{eq:by}
 b=2-\mu\dot\phi,\qquad y=-\frac{\ell\dot\phi}{b},\qquad
 w=\ell-\mu y,\qquad E=\nabla t-y\nabla f,
\end{equation}
and only consider functions with \(b>0\). Direct differentiation gives
\begin{equation}\label{eq:E}
 \nabla G=bE,\qquad
 w=\frac{2\ell}{b},\qquad \dot y=-\frac{w\ddot\phi}{b},
 \qquad \frac{|E|^2}{H}=(h-y)^2+|v|^2.
\end{equation}
In particular, \(\dot y=-2\ell\ddot\phi/b^2\) follows by differentiating the quotient in \eqref{eq:by}. No division by \(\ell\) is involved. If \(\ell=0\), we have \(y=w=\dot y=0\).

\begin{lemma}\label{lem:G}
For \(F\) defined by \eqref{eq:F} and \(b>0\), one has
\begin{equation}\label{eq:exact}
 \begin{split}
 \frac{\Lop G}{abH}
 &=\Q+D_1(h-y)+D_2(h-y)^2+D_3|v|^2\\
 &\quad+\frac{|\Bz|^2}a+\frac{\Ric(e,e)}{aH},
 \end{split}
\end{equation}
where \(\Q\) is given by \eqref{eq:Qintro} and
\begin{equation}\label{eq:D}
 \begin{split}
 D_1&=2d(X+y)-my-(m+qz)+2\mu\dot y,\\
 D_2&=d-a+\frac{\mu^2\ddot\phi}{b},\qquad
 D_3=\frac{\mu^2\ddot\phi}{ab}.
 \end{split}
\end{equation}
\end{lemma}

\begin{proof}
Put \(\xi=h-y\). By \eqref{eq:E}, \(\Lop G=\divg(b\mathcal A E)\). The product rule gives
\begin{equation}\label{eq:divbE}
 \frac{\Lop G}{b}
 =\Lop t-y\Lop f
 +\frac{\dot b}{b}\ip{\mathcal A\nabla s}{E}
 -\dot y\ip{\mathcal A\nabla s}{\nabla f}.
\end{equation}
Both of the last two terms must be retained. Since \(\nabla s=w\nabla f-\mu E\), we have
\begin{align*}
 \frac{\ip{\mathcal A\nabla s}{E}}{aH}
 &=w\xi-\mu\left(\xi^2+\frac{|v|^2}{a}\right),\\
 \frac{\ip{\mathcal A\nabla s}{\nabla f}}{aH}
 &=w-\mu\xi.
\end{align*}
Using \(\dot b=-\mu\ddot\phi\) and \(w\dot b/b=\mu\dot y\), we find that the sum of these two terms divided by \(aH\) is
\begin{equation}\label{eq:slope}
 \begin{split}
 &\frac{\dot b}b\left[w\xi-\mu\left(\xi^2+\frac{|v|^2}{a}\right)\right]
            -\dot y(w-\mu\xi)\\
 &\quad=-w\dot y+2\mu\dot y\,\xi
           +\frac{\mu^2\ddot\phi}{b}\left(\xi^2+\frac{|v|^2}{a}\right)\\
 &\quad=\frac{\ddot\phi}{b}\left[(w-\mu\xi)^2+\frac{\mu^2}{a}|v|^2\right].
 \end{split}
\end{equation}
The last expression is also obtained by applying the chain rule directly to \(G=2t+\phi(s)\). All three expressions are valid when \(\ell=0\).

By \eqref{eq:trace} and Lemma~\ref{lem:t}, the first two terms of \eqref{eq:divbE}, divided by \(aH\), give
\begin{align*}
 &d(X+y+\xi)^2-a(y+\xi)^2-(m+qz)(y+\xi)-\ell z\\
 &\qquad+y\big[aX+(a-1)(y+\xi)\big]
       +\frac{|\Bz|^2}{a}+\frac{\Ric(e,e)}{aH}.
\end{align*}
Adding \eqref{eq:slope}, the term independent of \(\xi,v,\Bz\) and the curvature is
\[
 d(X+y)^2-y^2+\big[aX-(m+qz)\big]y-\ell z-w\dot y=\Q,
\]
since \(aX-(m+qz)=-1+\rho z\). The coefficient of \(\xi\) is
\[
 2d(X+y)-2ay-(m+qz)+(a-1)y+2\mu\dot y=D_1 .
\]
The coefficients of \(\xi^2\) and \(|v|^2\) are \(D_2\) and \(D_3\) in \eqref{eq:D}, respectively. This proves \eqref{eq:exact}.
\end{proof}

\begin{proposition}\label{prop:reduce}
Same assumptions as Theorem \ref{th:main}. Suppose that for some \(0\le\tau\le2\) there exists a function \(\phi\in C^2(\R)\) with
\begin{equation}\label{eq:targets}
 \begin{split}
 &0<b_0\le b\le b_1,\qquad |\dot\phi|+|\ddot\phi|\le C_0,\\
 &\Q\ge c_0(1+z)^2,\qquad
      C_0^{-1}(1+z)^\tau\le e^{\phi(s)}\le C_0(1+z)^\tau
 \end{split}
\end{equation}
for all \(s\in\R\), where \(z=e^s\), \(c_0>0\). Then there are positive constants \(c,C\), depending only on \(n,m,p,q\) and the constants in \eqref{eq:targets}, such that on \(\Omr\)
\begin{equation}\label{eq:logdiff}
 \Lop G\ge cH(1+z)^2-C|\nabla G|^2-CK
         \ge c' F-C|\nabla G|^2-CK .
\end{equation}
\end{proposition}

\begin{proof}
It follows from \eqref{eq:by}, \eqref{eq:E} and \eqref{eq:targets} that \(y,w,\dot y\) are bounded. Hence \(|D_1|\le CX\) and \(|D_2|+|D_3|\le C\). Write \(D=|E|/\sqrt H\). Dropping the nonnegative term in \eqref{eq:exact}, we have
\[
 \frac{\Lop G}{abH}\ge c_0X^2-CXD-CD^2-\frac K{aH}
 \ge \frac{c_0}2X^2-C'D^2-\frac K{aH}.
\]
Since \(HD^2=b^{-2}|\nabla G|^2\), multiplication by \(abH\) gives
\[
 \Lop G\ge \frac{ab_0 c_0}{2}HX^2
         -\frac{a C'}{b_0}|\nabla G|^2-b_1 K .
\]
This proves the first inequality without any restriction on the size of \(H\) or the direction of \(\nabla G\). The second follows from \(F\le C_0HX^\tau\le C_0HX^2\), since \(X\ge1\) and \(\tau\le2\).
\end{proof}

\section{Construction of the auxiliary functions}\label{sec:prof}
In view of Proposition~\ref{prop:reduce}, our main purpose in this section is to establish the following result.

\begin{proposition}\label{prop:profile}
Assume that \(\mathrm{(H)}\) holds. For each \(\tau\) satisfying
\begin{equation}\label{eq:tau}
 0\le \tau\le2,\qquad 2-\mu\tau>0,
\end{equation}
there exists a smooth function \(\phi\) satisfying \eqref{eq:targets}. All the constants in \eqref{eq:targets} depend only on \(n,m,p,q,\tau\).
\end{proposition}

We shall use the following three choices.
\begin{equation}\label{eq:choices}
 \begin{array}{lll}
 \tau=0&\text{if }q=0,& F\asymp H,\\[2pt]
 \tau=2/m&\text{if }q>0,& F^{m/2}\asymp H^{m/2}+L,\\[2pt]
 \tau=2&\text{if }q>m-1,&
 F^{1/2}\asymp \sqrt H+u^p|\nabla u|^{q-m+1}.
 \end{array}
\end{equation}
Indeed, the values of \(2-\mu\tau\) in the last two cases are \(2q/m\) and \(2(q-m+1)\), respectively. The last column follows from \(azH^{m/2}=L\) and \(az\sqrt H=u^p|\nabla u|^{q-m+1}\). We first separate the growth condition on \(F\) from the lower bound for \(\Q\).

\subsection{A modification for large values of the quotient}
Fix a smooth nondecreasing function \(\eta\) on \(\R\) with \(0\le\eta\le1\), \(\eta=0\) on \((-\infty,0]\) and \(\eta=1\) on \([1,\infty)\).

\begin{lemma}\label{lem:tail}
Suppose that \(\phi_0\in C^\infty(\R)\) satisfies the first line of \eqref{eq:targets} and \(\Q_0\ge c_0(1+z)^2\), where \(\Q_0\) is computed by \eqref{eq:by} and \eqref{eq:Qintro} with \(\phi=\phi_0\). Suppose also that \(\phi_0\) is bounded on \((-\infty,0]\) and \(\dot\phi_0=\tau_0\) for all sufficiently large \(s\). Then for any \(\tau\) in \eqref{eq:tau}, we can modify \(\phi_0\) on a right half-line to obtain a smooth \(\phi\) satisfying \eqref{eq:targets}, possibly with different constants.
\end{lemma}

\begin{proof}
Choose \(J>1\) so large that \(\dot\phi_0(s)=\tau_0\) for \(s\ge J-1\), and let
\[
 \phi(s)=\phi_0(s)+(\tau-\tau_0)\int_{-\infty}^s\eta(v-J)\,\dd v.
\]
For \(s\le J\) nothing has been changed. For \(s\ge J\), \(b\) lies between \(2-\mu\tau_0\) and \(2-\mu\tau\), both of which are positive. Moreover,
\[
 |\dot\phi|\le|\tau|+|\tau_0|,\qquad
 |\ddot\phi|\le|\tau-\tau_0|\|\eta'\|_\infty .
\]
In particular, if \(\underline b=\min\{2-\mu\tau_0,2-\mu\tau\}\), then \eqref{eq:by} and \eqref{eq:E} give
\[
 |y|\le\frac{|\ell|(|\tau|+|\tau_0|)}{\underline b},\qquad
 |w|\le\frac{2|\ell|}{\underline b},\qquad
 |\dot y|\le\frac{2|\ell|\,|\tau-\tau_0|\,\|\eta'\|_\infty}{\underline b^2}.
\]
These bounds hold throughout the transition and are independent of \(J\). In particular, for \(s\ge J\),
\begin{equation}\label{eq:tailderiv}
 -w\dot y=\frac{4\ell^2}{b^3}(\tau-\tau_0)\eta'(s-J).
\end{equation}
This term is nonpositive if \(\tau<\tau_0\). We estimate its absolute value when expanding \eqref{eq:Qintro} as follows.
\[
 \Q=dz^2+\big[2d(1+y)+\rho y-\ell\big]z
       +d(1+y)^2-y^2-y-w\dot y .
\]
Hence \(\Q\ge dz^2-C(1+z)\) for \(s\ge J\). Taking \(e^J\ge\max\{1,4C/d\}\), we get \(\Q\ge dz^2/2\ge d(1+z)^2/8\) there. We now fix this \(J\). Since \(\phi(s)-\tau s\) is constant on \([J+1,\infty)\), \(\phi(s)-\tau\log(1+e^s)\) is bounded on this half-line. It is also bounded on \((-\infty,0]\) and on the remaining compact interval. This proves the assertion.
\end{proof}

If \(\ell\le0\), we take \(\phi_0=0\), since \(\Q_0=d(1+z)^2-\ell z\ge d(1+z)^2\). Applying Lemma~\ref{lem:tail} with \(\tau_0=0\) proves Proposition~\ref{prop:profile} in this case, including \(\ell=0\). When \(\ell=0\), we have \(y=w=0\) even after the modification. In particular, when also \(q=m\), we have \(p=-1\), \(z=1/a\) and \(F\) is a constant multiple of \(H\). The integral formula below would be undefined in this case, and we will use it only for \(\ell>0\).

For \(\ell>0\), it is convenient to prescribe \(y\) first. If \(w=\ell-\mu y>0\), define
\begin{equation}\label{eq:recover}
 \phi_0(s)=-2\int_0^s\frac{y(v)}{\ell-\mu y(v)}\,\dd v.
\end{equation}
Then
\[
 2-\mu\dot\phi_0=\frac{2\ell}{w},\qquad
 -\frac{\ell\dot\phi_0}{2-\mu\dot\phi_0}=y,\qquad
 \ddot\phi_0=-\frac{2\ell\dot y}{w^2}.
\]
For the first line of \eqref{eq:targets} it therefore suffices to keep \(y,\dot y\) bounded and \(w\) bounded away from zero. The boundedness of \(\phi_0\) near \(-\infty\) will be verified separately. The formula also works for \(\mu=0\).

\subsection{An affine function for \texorpdfstring{\(q\le m\)}{q at most m}}
In this subsection we assume \(\ell>0\), \(\mu\ge0\). To obtain a quadratic polynomial in \(z\) from \eqref{eq:Qintro}, let
\[
 y=A-cz,\qquad A,c\ge0 .
\]
Then \(w=\ell-\mu A+\mu cz\) and \(\dot y=-cz\). We define
\begin{equation}\label{eq:P}
 \begin{split}
 P_0(A)&=(1+A)\big[d(1+A)-A\big],\\
 P_1(A,c)&=(1-c)\big[2d(1+A)-\ell\big]
               +c+(1-\rho)cA+\rho A,\\
 P_2(c)&=(1-c)\big[d(1-c)-\rho c\big].
 \end{split}
\end{equation}
In fact we have
\begin{equation}\label{eq:poly}
 \Q=P_0(A)+P_1(A,c)z+P_2(c)z^2 .
\end{equation}
To verify this equality we record separately the terms in \eqref{eq:Qintro},
\begin{align*}
 d(1+z+y)^2&=d(1+A)^2+2d(1+A)(1-c)z+d(1-c)^2z^2,\\
 -y^2-y&=-A^2-A+(2A+1)cz-c^2z^2,\\
 \rho zy-\ell z&=(\rho A-\ell)z-\rho cz^2,\\
 -w\dot y&=c(\ell-\mu A)z+\mu c^2z^2.
\end{align*}
Collecting the coefficients and using \(\mu-1=\rho\) gives \eqref{eq:poly}.

\begin{lemma}\label{lem:params}
Under \(\mathrm{(H)}\), if \(\ell>0\) and \(q\le m\), there are \(A\ge0\) and \(0<c<1\) such that
\begin{equation}\label{eq:strict}
 P_0(A)>0,\quad P_1(A,c)>0,\quad P_2(c)>0,\quad \ell-\mu A>0 .
\end{equation}
In addition, \(P_0(\theta A)\) and \(P_2(\theta c)\) have uniform positive lower bounds for \(0\le\theta\le1\).
\end{lemma}

\begin{proof}
For \(0\le c<1\) write
\[
 \zeta=\frac{c}{1-c},\qquad c=\frac{\zeta}{1+\zeta}.
\]
Factoring out \(1-c\) in the last two coefficients of \eqref{eq:P}, we obtain
\begin{equation}\label{eq:rescaled}
 \begin{split}
 \frac{P_0(A)}{1+A}&=d-(1-d)A,\\
 \frac{P_1(A,c)}{1-c}&=(2d+\zeta)(1+A)+\rho A-\ell,\\
 \frac{P_2(c)}{(1-c)^2}&=d-\rho\zeta .
 \end{split}
\end{equation}
Indeed, \(c+(1-\rho)cA+\rho A=c(1+A)+\rho(1-c)A\). We shall choose \(A\) and \(\zeta\) simultaneously.

\step{Case 1. \(m-1\le q\le m\)}
We have \(-1\le\rho\le0\). Take \(A=0\) and \(\zeta=\ell\), so that \(c=\ell/(1+\ell)\). Then
\[
 P_0(0)=d,\qquad P_1(0,c)=2d(1-c),\qquad
 P_2(\theta c)\ge d(1-c)^2\quad(0\le\theta\le1).
\]
Also \(\ell-\mu A=\ell>0\). This choice covers both \(q=m-1\) and \(q=m\).

\step{Case 2. \(0\le q<m-1\)}
Here \(\rho>0\) and \(\mu=1+\rho\). Put
\begin{equation}\label{eq:paramsstar}
 \Astar=\begin{cases}d/(1-d),& d<1,\\+\infty,& d\ge1,\end{cases}
 \qquad \zeta_*=\frac d\rho,\qquad
 \cstar=\frac{\zeta_*}{1+\zeta_*}=\frac{d}{d+\rho}.
\end{equation}
By \eqref{eq:rescaled}, the restrictions from \(P_0,P_2\) and the denominator in \eqref{eq:recover} are \(A<A_1\) and \(\zeta<\zeta_*\), where
\[
 A_1=\min\{\Astar,\ell/\mu\}>0 .
\]
The middle expression in \eqref{eq:rescaled} is increasing in each variable. We first compute its value at \(A_1,\zeta_*\). Let
\begin{equation}\label{eq:lin}
 \Gamma=\frac{P_1(A_1,\cstar)}{1-\cstar}
        =(2d+d/\rho)(1+A_1)+\rho A_1-\ell .
\end{equation}
If \(A_1=\ell/\mu\), then \(d(1+A_1)\ge A_1\), and hence
\[
 \Gamma=(2d+d/\rho)(1+A_1)-A_1
       \ge (1+1/\rho)A_1>0.
\]
This includes \(m\ge n\) and the case \(\Astar=\ell/\mu\). If \(A_1=\Astar<\ell/\mu\), then \(m<n\) and \(d(1+\Astar)=\Astar\). In this case,
\begin{equation}\label{eq:criticalgap}
 \Gamma=\Astar(2+1/\rho+\rho)-\ell
       =\frac{(m-1)(m-q)^2}{(n-m)(m-1-q)}-\ell
       =\ls-\ell>0
\end{equation}
by \(\mathrm{(H)}\).

We now move both parameters into the open intervals. Set
\begin{equation}\label{eq:shrink}
 \begin{split}
 L_*&=(2d+\rho+\zeta_*)A_1+(1+A_1)\zeta_*,\qquad
 \varepsilon=\min\left\{\tfrac12,\frac{\Gamma}{2L_*}\right\},\\
 A&=(1-\varepsilon)A_1,\qquad
 \zeta=(1-\varepsilon)\zeta_*,\qquad c=\frac{\zeta}{1+\zeta}.
 \end{split}
\end{equation}
Subtracting the middle expression of \eqref{eq:rescaled} from \eqref{eq:lin}, we get
\begin{align*}
 \Gamma-\frac{P_1(A,c)}{1-c}
 &=(2d+\rho+\zeta_*)(A_1-A)+(1+A)(\zeta_*-\zeta)\\
 &=\varepsilon L_*-\varepsilon^2A_1\zeta_*
 \le\varepsilon L_*\le\Gamma/2 .
\end{align*}
Thus \(P_1(A,c)\ge(1-c)\Gamma/2\) and \(\ell-\mu A\ge\varepsilon\ell\). For \(0\le\theta\le1\) we also have
\begin{equation}\label{eq:unifedges}
 \begin{split}
 P_0(\theta A)&\ge\varepsilon d,\\
 P_2(\theta c)&\ge (1-c)^2(d-\rho\zeta)
                 =\varepsilon d(1-c)^2 .
 \end{split}
\end{equation}
Indeed, when \(d<1\) we have \((1-d)\theta A\le (1-\varepsilon)d\), and when \(d\ge1\) the first line of \eqref{eq:rescaled} is at least \(d\). For the second bound, use \(\theta c/(1-\theta c)\le\zeta\). This proves the lemma.
\end{proof}

For fixed \(1<m<n\) and \(0\le q<m-1\), it is useful to see what happens as \(\ell\) increases to \(\ls\). Since
\[
 \ls-\mu\Astar=\frac{\mu\Astar}{\rho}>0,
\]
we have \(A_1=\Astar\) near \(\ls\), so that \(L_*\) is fixed and \(\varepsilon=(\ls-\ell)/(2L_*)\) there. In this range
\[
 P_0(A)=(1+A)d\varepsilon,\quad
 P_2(c)=(1-c)^2d\varepsilon,\quad
 \frac{\ls-\ell}{2}\le\frac{P_1(A,c)}{1-c}\le\ls-\ell .
\]
In particular, each coefficient for this choice is comparable to \(\ls-\ell\), with constants depending on \(n,m,q\). At \(\ell=\ls\), substitution of the limiting pair \((\Astar,\cstar)\) into \eqref{eq:rescaled} gives three zero coefficients. Thus the positive lower bound in this construction depends on the distance to \(\ls\).

\subsection{A cut-off in the logarithm of the quotient}
The affine choice made above need not give a function \(F\) comparable to the desired quantities. For instance, if \(A>0\), then \(\dot\phi_0\to-2A/(\ell-\mu A)\) as \(s\to-\infty\). In this case \(\phi_0\) is unbounded at the left end. We modify the affine function as follows.

\begin{lemma}\label{lem:cut}
Under the assumptions of Lemma~\ref{lem:params}, there exists \(y\in C^\infty_0(\R)\) such that \(w\ge c_1>0\) and \(\Q\ge c_2(1+z)^2\) on \(\R\), where \(\Q\) is evaluated using the prescribed \(y\).
\end{lemma}

\begin{proof}
Fix \(A,c\) as in Lemma~\ref{lem:params}. For a constant \(0\le\theta\le1\), put
\[
 \mathcal P_\theta(z)=P_0(\theta A)+P_1(\theta A,\theta c)z+P_2(\theta c)z^2 .
\]
We first estimate this polynomial, keeping \(\theta\) fixed when differentiating the affine function. Let
\[
 \alpha_0=\min\{P_0(A),P_1(A,c)/2,P_2(c)\}>0.
\]
Then \(\mathcal P_1(z)\ge\alpha_0(1+z)^2\), since the coefficient of \(z\) is at least \(2\alpha_0\). For \(0\le\theta<1\) we do not assume that \(P_1(\theta A,\theta c)\) is positive. In fact, \(P_1(0,0)=2d-\ell\). By Lemma~\ref{lem:params} we can take
\[
 b_*=\begin{cases}
 d(1-c)^2,&\rho\le0,\\
 \varepsilon d(1-c)^2,&\rho>0,
 \end{cases}
 \qquad B_*=1+\max_{0\le\theta\le1}|P_1(\theta A,\theta c)|
\]
so that \(\mathcal P_\theta(z)\ge b_*(1+z^2)-B_*z\).

Let \(T\ge1\) satisfy \(B_*e^{-T}\le b_*/2\). For \(s\le-T\) the term \(B_*z\) is at most \(b_*/2\). For \(s\ge T\) it is at most \(b_*z^2/2\). Thus
\[
 \mathcal P_\theta(z)\ge
 \begin{cases}
 b_*(1/2+z^2),&s\le-T,\\
 b_*(1+z^2/2),&s\ge T .
 \end{cases}
\]
In particular, since \(2(1+z^2)\ge(1+z)^2\), we obtain
\begin{equation}\label{eq:uni}
 \mathcal P_\theta(z)\ge\tfrac14 b_*(1+z)^2
 \qquad (|s|\ge T,\ 0\le\theta\le1).
\end{equation}

We next allow \(\theta\) to vary with \(s\). With \(\eta\) as in Lemma~\ref{lem:tail}, set
\begin{equation}\label{eq:bothends}
 \theta(s)=\eta(2+s/T)\eta(2-s/T),\qquad
 y(s)=\theta(s)(A-cz),\qquad z=e^s .
\end{equation}
Then \(\theta=1\) on \([-T,T]\) and \(\theta=0\) for \(|s|\ge2T\). Since the other factor is identically one whenever either factor varies,
\[
 \dot\theta(s)=
 \begin{cases}
 T^{-1}\eta'(2+s/T),&-2T<s<-T,\\
 -T^{-1}\eta'(2-s/T),&T<s<2T,\\
 0,&\text{otherwise}.
 \end{cases}
\]
The formula is smooth at the endpoints since \(\eta\) is constant on both exterior intervals. In particular, \(|\dot\theta|\le\|\eta'\|_\infty/T\).

For this choice of \(y\) we have
\[
 w=\ell-\mu\theta A+\mu\theta cz,\qquad
 \dot y=-\theta cz+\dot\theta(A-cz).
\]
In \eqref{eq:Qintro} the term \(w\theta cz\) is already included in \(\mathcal P_\theta\). The full expression is
\begin{equation}\label{eq:cuterror}
 \begin{split}
 \Q&=\mathcal P_{\theta(s)}(z)-w\dot\theta(A-cz),\\
 -w\dot\theta(A-cz)
 &=\dot\theta\big[-A(\ell-\mu\theta A)
       +c(\ell-2\mu\theta A)z+\mu\theta c^2z^2\big].
 \end{split}
\end{equation}
In particular the last term on the right can be negative on the right transition interval. Since \(\mu\ge0\), we have \(\ell-\mu A\le w\le\ell+\mu cz\). On both transition intervals we therefore get
\[
 |w\dot\theta(A-cz)|
 \le \frac{\|\eta'\|_\infty}{T}(\ell+\mu c)(A+c)(1+z)^2 .
\]
We now fix
\[
 T=\max\left\{1,\ \log\frac{2B_*}{b_*},\
       \frac{8\|\eta'\|_\infty(\ell+\mu c)(A+c)}{b_*}\right\}.
\]
All the quantities on the right have been chosen independently of \(T\). For \(|s|\ge T\), \eqref{eq:uni} and \eqref{eq:cuterror} give \(\Q\ge b_*(1+z)^2/8\). For \(|s|\le T\), \(\Q=\mathcal P_1(z)\). We have proved on the whole real line that
\begin{equation}\label{eq:bothbounds}
 w\ge\ell-\mu A>0,\qquad
 \Q\ge\min\{\alpha_0,b_*/8\}(1+z)^2 .
\end{equation}
This completes the proof.
\end{proof}

We finish the construction when \(q\le m\) and \(\ell>0\). The function \(y\) in \eqref{eq:bothends} is supported in \([-2T,2T]\). Thus \(y,\dot y\) are bounded, and the upper bound for \(w\) on the whole line is \(\ell+\mu c e^{2T}\). For \(\phi_0\) defined by \eqref{eq:recover} we obtain
\[
 0<\frac{2\ell}{\ell+\mu c e^{2T}}\le
 2-\mu\dot\phi_0\le\frac{2\ell}{\ell-\mu A},\qquad
 \ddot\phi_0=-\frac{2\ell}{w^2}\big[-\theta cz+\dot\theta(A-cz)\big].
\]
In particular the coefficients in \eqref{eq:D} involve only the first derivative of \(\theta\). The function \(\phi_0\) is bounded and constant at both ends. These bounds are for fixed indices and need not be uniform as \(\ell\) tends to \(\ls\).

Finally we use Lemma~\ref{lem:tail} with \(\tau_0=0\) and \(J>2T+1\), so that the last change of slope does not meet either transition interval in \eqref{eq:bothends}. For \(s\ge J\), \(\dot\phi=\tau\eta(s-J)\), and
\[
 b\ge 2-\mu\tau>0,\qquad
 -w\dot y=\frac{4\ell^2\tau}{b^3}\eta'(s-J)\ge0 .
\]
The latter identity is for the new \(y\) defined by \eqref{eq:by}. When \(\tau=0\) there is no further change. In particular the construction applies to \(q=0\) with \(\tau=0\), and to \(q=m\) with \(b=2\). Together with the case \(\ell\le0\) treated after Lemma~\ref{lem:tail}, this proves Proposition~\ref{prop:profile} for \(q\le m\).

\subsection{The case \texorpdfstring{\(q>m\)}{q greater than m}}
In view of Lemma~\ref{lem:tail} and the discussion following it, it suffices to consider \(\ell>0\). Put \(r=q-m>0\) in this subsection. Write \(y=-k\). Now \(w=\ell-rk\). Since \(\rho=-1-r\), we have
\begin{align}
 \Q&=d(1+z-k)^2-k^2+k+(1+r)zk-\ell z+(\ell-rk)\dot k\notag\\
 &=d(1+z-k)^2+k(1+z-k)-(\ell-rk)(z-\dot k).\label{eq:cap}
\end{align}
This decomposition will be useful at two different stages. We first smooth the function \(\min\{z,k_0\}\) in the variable \(z\), where \(k_0<\ell/r\) will be fixed below. We then modify the slope of \(\phi\) on a disjoint interval of the variable \(s\). The signs of the terms involving \(\dot k\) in these two steps require separate consideration.

\begin{lemma}\label{lem:cap}
For \(q>m\) and \(\ell>0\), there exists a smooth nonnegative bounded function \(k(s)\) equal to \(e^s\) for small \(e^s\) and equal to a positive constant for large \(e^s\), such that
\[
 \inf_{\R}(\ell-rk)>0,\qquad \inf_{\R}\frac{\Q}{(1+e^s)^2}>0 .
\]
\end{lemma}

\begin{proof}
Let
\begin{equation}\label{eq:height}
 \delta=\frac{r}{2(\ell+r)},\qquad k_0=\frac{\ell}{r+\delta}.
\end{equation}
Then \(0<\delta<1/2\), \(\ell-rk_0=\delta k_0>0\), and
\[
 \delta k_0<\frac{\delta\ell}r=\frac{\ell}{2(\ell+r)}<\frac12 .
\]
The choice of \(k_0\) has two consequences. It leaves a positive gap between \(k_0\) and \(\ell/r\), and gives \(\ell-rk_0<\min\{1,k_0\}/2\). We use the first property in recovering \(\phi_0\) and the second in smoothing \(\min\{z,k_0\}\).

Let \(\omega\in C^\infty_0((-1,1))\) be even, nonnegative and of integral one. Choose
\begin{equation}\label{eq:width}
 0<\varepsilon<\frac14\min\{k_0,k_0/r,1/r\}.
\end{equation}
For \(z\in\R\) let \(K_0(z)=\min\{z,k_0\}\) and set
\[
 K_\varepsilon(z)=\int_{-1}^1 K_0(z-\varepsilon v)\omega(v)\,\dd v,
 \qquad k(s)=K_\varepsilon(e^s).
\]
Since \(K_0\) is Lipschitz, its distributional derivative is the bounded function \(\mathbf1_{(-\infty,k_0)}\). Convolution gives a smooth function \(K_\varepsilon\) and
\[
 K_\varepsilon'(z)=\int_{-1}^1
       \mathbf1_{\{z-\varepsilon v<k_0\}}\omega(v)\,\dd v,\qquad
 \dot k=z K_\varepsilon'(z).
\]
In particular \(0\le K_\varepsilon'\le1\) and \(K_\varepsilon\) is nondecreasing. By evenness of \(\omega\), \(K_\varepsilon(z)=z\) for \(z\le k_0-\varepsilon\). Also \(K_\varepsilon(z)=k_0\) for \(z\ge k_0+\varepsilon\). Integrating the two upper bounds \(K_0(z-\varepsilon v)\le z-\varepsilon v\) and \(K_0(z-\varepsilon v)\le k_0\), we obtain for \(z=e^s>0\)
\begin{equation}\label{eq:cap1}
 0<k\le\min\{z,k_0\},\qquad
 0\le\dot k\le k_0+\varepsilon,\qquad
 \delta k_0\le w=\ell-rk\le\ell .
\end{equation}
Here the bound for \(\dot k\) follows since \(K_\varepsilon'\) vanishes above \(k_0+\varepsilon\). To see explicitly what happens for \(|z-k_0|<\varepsilon\), put \(\alpha=(z-k_0)/\varepsilon\). Then
\begin{align*}
 k&=k_0\int_{-1}^{\alpha}\omega(v)\,\dd v+
       \int_{\alpha}^1(z-\varepsilon v)\omega(v)\,\dd v,\\
 \dot k&=z\int_{\alpha}^1\omega(v)\,\dd v,\qquad
 z-\dot k=z\int_{-1}^{\alpha}\omega(v)\,\dd v .
\end{align*}
The two boundary terms in differentiating the integrals cancel since \(z-\varepsilon\alpha=k_0\). Thus \(0\le\dot k\le z\), but the term \(-w(z-\dot k)\) in \eqref{eq:cap} can be strictly negative.

It remains to estimate the last two terms of \eqref{eq:cap}. If \(0<z\le k_0-\varepsilon\), we have \(k=\dot k=z\), so their sum is \(z\). If \(z\ge k_0-\varepsilon\), monotonicity and \eqref{eq:width} imply
\[
 k\ge k_0-\varepsilon>\tfrac34 k_0,\qquad
 0<w\le\delta k_0+r\varepsilon<\tfrac34\min\{1,k_0\}.
\]
In particular \(w<1\) and \(w<k\). As \(k\le z\) and \(\dot k\ge0\), it follows that
\begin{equation}\label{eq:cap2}
 \begin{split}
 k(1+z-k)-w(z-\dot k)
 &= k(1-w)+(k-w)(z-k)+w\dot k\\
 &\ge 0 .
 \end{split}
\end{equation}
The only condition on the derivative used in \eqref{eq:cap2} is \(\dot k\ge0\). Thus the estimate holds both in the smoothing interval and on the constant part. Finally,
\[
 (1+k_0)(1+z-k)\ge(1+k)(1+z-k)=1+z+k(z-k)\ge1+z .
\]
Consequently \eqref{eq:cap} gives, for all \(s\in\R\),
\begin{equation}\label{eq:fullcap}
 \Q\ge d(1+z-k)^2\ge\frac{d}{(1+k_0)^2}(1+z)^2 .
\end{equation}
\end{proof}

\begin{proof}[Proof of Proposition~\ref{prop:profile}]
It remains to discuss the case of Lemma~\ref{lem:cap}. Take \(y=-k\) and define \(\phi_0\) by \eqref{eq:recover}, so
\[
 \dot\phi_0=\frac{2k}{\ell-rk},\quad
 \ddot\phi_0=\frac{2\ell\dot k}{(\ell-rk)^2},\quad
 2-\mu\dot\phi_0=\frac{2\ell}{\ell-rk}.
\]
By \eqref{eq:cap1} we have
\[
 0\le\dot\phi_0\le\frac2\delta,\qquad
 0\le\ddot\phi_0\le\frac{2\ell(k_0+\varepsilon)}{(\delta k_0)^2},
 \qquad 2\le 2-\mu\dot\phi_0\le\frac{2\ell}{\delta k_0}.
\]
For small \(z\), \(k=z\) and \(\dot\phi_0=O(e^s)\), which is integrable near \(-\infty\). For \(z\ge k_0+\varepsilon\) we have \(\dot\phi_0=\tau_0:=2/\delta\).

We give the terms of \eqref{eq:exact} involving \(\dot k\) explicitly. For \(\phi_0\) one has \(b=2\ell/w\), \(\ddot\phi_0/b=\dot k/w\) and \(\xi=h+k\). Thus \eqref{eq:slope} becomes
\begin{equation}\label{eq:squareslope}
 \begin{split}
 w\dot k+2r\dot k\,\xi+\frac{r^2\dot k}{w}
      \left(\xi^2+\frac{|v|^2}{a}\right)
 &=\frac{\dot k}{w}
      \left[(w+r\xi)^2+\frac{r^2}{a}|v|^2\right].
 \end{split}
\end{equation}
In particular the coefficient of \(\xi\) in \eqref{eq:exact} is
\(2d(X-k)+mk-(m+qz)+2r\dot k\). The entire expression in \eqref{eq:squareslope} is nonnegative on the smoothing interval. In applying Proposition~\ref{prop:reduce} we retain \(w\dot k\) in \(\Q\) and estimate the terms in \(\xi,\xi^2,|v|^2\) using \eqref{eq:cap1}. Only \(K_\varepsilon'\) occurs, since \(k\) prescribes \(\dot\phi_0\) through \eqref{eq:recover}. No bound on \(K_\varepsilon''\) is needed.

We now apply Lemma~\ref{lem:tail} with \(e^{J-1}>k_0+\varepsilon\). We record the effect of this last change on \eqref{eq:cap}. For \(s\ge J\) put
\[
 \theta=\tau_0+(\tau-\tau_0)\eta(s-J),\qquad
 k_\tau=\frac{\ell\theta}{2+r\theta},\qquad
 w_\tau=\ell-rk_\tau=\frac{2\ell}{2+r\theta}.
\]
In fact \(\dot\phi=\theta\) and \(y=-k_\tau\) on this half-line. Since \(0\le\tau\le2<\tau_0\), we have
\[
 0\le k_\tau\le k_0,\qquad
 \delta k_0\le w_\tau\le\ell,\qquad
 \dot k_\tau=\frac{2\ell(\tau-\tau_0)\eta'(s-J)}{(2+r\theta)^2}\le0.
\]
With \(k,w,\xi\) replaced by \(k_\tau,w_\tau,h+k_\tau\), respectively, the right hand side of \eqref{eq:squareslope} is now nonpositive. Its constant term satisfies
\[
 -C_\eta\le w_\tau\dot k_\tau\le0,\qquad
 C_\eta=\tfrac12\ell^2(\tau_0-\tau)\|\eta'\|_\infty ,
\]
in agreement with \eqref{eq:tailderiv}. The remaining coefficients in \eqref{eq:squareslope} are bounded independently of \(J\), since \(w_\tau\ge\delta k_0\). For \(s\ge J\), \(z>k_0\) and \eqref{eq:cap} yields
\begin{align*}
 \Q
 &=d(1+z-k_\tau)^2+k_\tau(1+z-k_\tau)-w_\tau z+w_\tau\dot k_\tau\\
 &\ge dz^2-(2dk_0+\ell)z-C_\eta.
\end{align*}
Increasing \(J\) so that
\[
 e^J\ge\max\left\{1,\ \frac{4(2dk_0+\ell)}d,\ 2\sqrt{C_\eta/d}\right\},
\]
we get \(\Q\ge dz^2/2\ge d(1+z)^2/8\) on this half-line. For \(s\le J\) we still have \eqref{eq:fullcap}. Hence the lower bound for \(\Q/(1+z)^2\) can be taken to be \(\min\{d/(1+k_0)^2,d/8\}\). The other assertions follow from Lemma~\ref{lem:tail}. For instance, one may take \(\varepsilon=\tfrac18\min\{k_0,k_0/r,1/r\}\) in \eqref{eq:width}. With \(\eta\) and \(\omega\) fixed once and for all, the constants depend only on \(n,m,p,q,\tau\).
\end{proof}

\begin{remark}
The last modification is useful even when \(q>m\). Indeed \(2/\delta>2\), so \(H\exp(\phi_0)\) can grow faster than \(H(1+z)^2\) for large \(z\). Changing the final derivative to \(2\) gives both the last estimate in \eqref{eq:choices} and the inequality \(F\le CH(1+z)^2\) required in Proposition~\ref{prop:reduce}.
\end{remark}

\begin{remark}
For \(m=2\), \(n\ge3\) and \(0<q<2\) we compare the auxiliary function above with that of Wu, Yan and Zhu \cite[formula (2.6)]{WYZ1}. Their variables \(h,t\) coincide with our \(H,z\), respectively, since here \(a=1\). Putting \(\mu=2-q\) and denoting their free parameter by \(\beta_0\), we can write their function as
\[
 G_{\beta_0}=u^{-\mu\beta_0/2}H^{\mu/2}e^{\Phi(z)} .
\]
For \(\beta_0=0\) take \(\Phi(z)=(\mu/2)\phi_0(\log z)\), where \(\phi_0\) is bounded and constant at both ends as above. We extend \(\Phi\) to zero by its constant value near zero. Then
\[
 G_0=(H e^{\phi_0})^{\mu/2},\qquad
 1-z\Phi'(z)=1-\frac{\mu}{2}\dot\phi_0>0.
\]
Thus \(G_0\) and \(H e^{\phi_0}\) have the same critical points on the regular set before the final change of slope. This comparison concerns the form of the auxiliary function. In particular, the condition \(z\Phi'(z)\ge0\) in \cite[formula \textup{(2.12)}]{WYZ1} is not needed here. For the local estimate we also control the terms containing first derivatives away from critical points of the auxiliary function. Lemma~\ref{lem:G} gives these terms explicitly. Moreover, the change in Lemma~\ref{lem:tail} allows us to estimate the source together with the logarithmic gradient by a single function. The above identification by a positive power uses \(\mu>0\), whereas the differential identity in Section~\ref{sec:id} is valid for either sign of \(\mu\) and also for \(\mu=0\).
\end{remark}

\section{Proofs of the local gradient estimates}\label{sec:iteration}

\subsection{A differential inequality}
Suppose \(\mathrm{(H)}\) holds and \(u\) solves \eqref{eq:main} in \(\Omega\). For a given \(\tau\) satisfying \eqref{eq:tau} fix the function \(\phi\) constructed in Proposition~\ref{prop:profile}, independently of \(u\) and \(\Omega\). In the proof of the differential inequality the constants may depend on \(n,m,p,q,\tau\). We write
\[
 a_-=\min\{1,a\},\qquad a_+=\max\{1,a\},\qquad
 |\xi|_{\mathcal A}^2=\ip{\mathcal A\xi}{\xi}.
\]
Thus \(a_-|\xi|^2\le|\xi|_{\mathcal A}^2\le a_+|\xi|^2\) by \eqref{eq:elliptic}. Define \(F\) on \(\Omr\) by \eqref{eq:F}. We first verify that \(F\) extends continuously by zero to the critical set of \(u\). Indeed, by \eqref{eq:targets},
\begin{equation}\label{eq:extend}
 F\asymp H(1+z)^\tau
 \asymp H+a^{-\tau} u^{\ell\tau}H^{1-\mu\tau/2}.
\end{equation}
The exponent \(1-\mu\tau/2\) is strictly positive by \eqref{eq:tau}, and \(u\) stays in a compact subinterval of \((0,\infty)\) in a neighborhood of each point of \(\Omega\). For the three choices in \eqref{eq:choices} this exponent is, respectively, \(1\), \(q/m\) and \(q-m+1\). Thus we set \(F=0\) on \(\Omega-\Omr\) and obtain a continuous function on \(\Omega\). This argument also applies when \(z\) tends to infinity. Neither \(s\) nor \(G\) needs to be defined there. If \(\Omr\) is empty, the extension is simply \(F\equiv0\).

Extend \(\mathcal A\) by \(I\) on \(\Omega-\Omr\). The resulting tensor is measurable and satisfies \eqref{eq:elliptic} throughout \(\Omega\). As usual, an inequality \(\Lop W\ge h\) is understood weakly if
\[
 -\int_{\Omega}\ip{\mathcal A\nabla W}{\nabla\eta}\,\dv
 \ge\int_\Omega h\eta\,\dv,\qquad 0\le\eta\in C_0^\infty(\Omega).
\]

\begin{lemma}\label{lem:trunc}
Assume \(\Ric\ge-Kg\) with \(K\ge0\). There exist \(\sigma\ge1\), \(C_1>0\) and \(c_1>0\), depending only on \(n,m,p,q,\tau\), such that
\begin{equation}\label{eq:W}
 W=\big(F^\sigma-(C_1K)^\sigma\big)_+
\end{equation}
belongs to \(C(\Omega)\cap W^{1,2}_{\loc}(\Omega)\) and satisfies
\begin{equation}\label{eq:sub}
 \Lop W\ge c_1 W^{1+1/\sigma}\qquad\text{weakly in }\Omega .
\end{equation}
In particular, when \(K=0\) the assertion holds for \(F^\sigma\) itself.
\end{lemma}

\begin{proof}
Let \(V=F^\sigma\). At first we work on \(\Omr\), where \(V=\exp(\sigma G)\). By \eqref{eq:logdiff},
\begin{align*}
 \Lop V
 &=\sigma V\big(\Lop G+\sigma|\nabla G|_{\mathcal A}^2\big)\\
 &\ge\sigma V\big(c'F+(\sigma a_--C)|\nabla G|^2-CK\big).
\end{align*}
Taking \(\sigma=\max\{1,C/a_-\}\), \(c_2=\sigma c'\) and \(C_2=\sigma C\), we get
\begin{equation}\label{eq:v}
 \Lop V\ge c_2 V^{1+1/\sigma}-C_2KV\qquad\text{on }\Omr .
\end{equation}
Put \(C_1=2C_2/c_2\), \(S=(C_1K)^\sigma\) and \(c_1=c_2/2\). Wherever \(V>S\), we have \(C_2K\le(c_2/2)V^{1/\sigma}\), so that \(\Lop V\ge c_1 V^{1+1/\sigma}\) there. At this stage we know only that \(V\) is continuous across the critical set.

\step{Step 1. A smooth truncation}
With \(\eta\) as in Section~\ref{sec:prof}, for \(\varepsilon>0\) put
\[
 \psi_\varepsilon(t)=\int_{-\infty}^t\eta(v/\varepsilon-1)\,\dd v,\qquad
 W_\varepsilon=\psi_\varepsilon(V-S).
\]
Then \(\psi_\varepsilon=0\) on \((-\infty,\varepsilon]\), \(\psi_\varepsilon'=1\) on \([2\varepsilon,\infty)\), \(0\le\psi_\varepsilon'\le1\) and \(\psi_\varepsilon''\ge0\). In particular,
\[
 0\le t_+-\psi_\varepsilon(t)\le2\varepsilon,\qquad
 0\le\psi_\varepsilon(t)\le t_+\psi_\varepsilon'(t).
\]
The second inequality follows by monotonicity of the integrand. The set \(\{V<S+\varepsilon\}\) is an open neighborhood of \(\{\nabla u=0\}\) on which \(W_\varepsilon=0\). On \(\Omr\) both \(V\) and \(\mathcal A\) are smooth. Thus \(W_\varepsilon\) and the vector field \(\mathcal A\nabla W_\varepsilon\) are smooth throughout \(\Omega\).

On \(\{V>S\}\), evaluating the derivatives of \(\psi_\varepsilon\) at \(V-S\), we obtain
\begin{align*}
 \Lop W_\varepsilon
 &=\psi_\varepsilon'\Lop V+\psi_\varepsilon''|\nabla V|_{\mathcal A}^2\\
 &\ge c_1\psi_\varepsilon' V^{1+1/\sigma}
 \ge c_1(\psi_\varepsilon' V)^{1+1/\sigma}
 \ge c_1 W_\varepsilon^{1+1/\sigma}.
\end{align*}
The same inequality holds on \(\{V\le S\}\) since \(W_\varepsilon\) vanishes in a neighborhood of this set. There is no derivative of the extension of \(\mathcal A\) to be estimated.

\step{Step 2. Passage to the critical set}
For \(0\le\xi\in C^\infty_0(\Omega)\), test the last inequality with \(\xi^2 W_\varepsilon\). Completing the square gives
\begin{equation}\label{eq:localenergy}
 \begin{split}
 &\int_\Omega|\nabla(\xi W_\varepsilon)|_{\mathcal A}^2\,\dv
       +c_1\int_\Omega\xi^2W_\varepsilon^{2+1/\sigma}\,\dv\\
 &\qquad\le\int_\Omega W_\varepsilon^2|\nabla\xi|_{\mathcal A}^2\,\dv
 \le a_+\int_\Omega W^2|\nabla\xi|^2\,\dv .
 \end{split}
\end{equation}
The right hand side is finite by continuity. Taking \(\xi=1\) near any prescribed compact subset gives a local \(L^2\) bound for \(\nabla W_\varepsilon\) independent of \(\varepsilon\).

Define \(Y=\nabla V\) on \(\{V>S\}\) and \(Y=0\) elsewhere. This definition uses only classical derivatives on the regular set. We have
\[
 \nabla W_\varepsilon=\psi_\varepsilon'(V-S)Y\longrightarrow Y
 \quad\text{pointwise},\qquad
 |\nabla W_\varepsilon|\le |Y| .
\]
Fatou's lemma and \eqref{eq:localenergy} first give \(Y\in L^2_{\loc}\). Dominated convergence then gives strong convergence of the gradients in \(L^2_{\loc}\). Since \(0\le W-W_\varepsilon\le2\varepsilon\), closedness of the weak gradient gives \(W\in W^{1,2}_{\loc}(\Omega)\) and
\begin{equation}\label{eq:Wgradient}
 \nabla W=Y=
 \begin{cases}
 \nabla V,& V>S,\\
 0,& V\le S
 \end{cases}
 \quad\text{a.e. in }\Omega .
\end{equation}
For any nonnegative \(\xi\in C^\infty_0(\Omega)\) we may now let \(\varepsilon\to0^+\) in
\[
 -\int_\Omega\ip{\mathcal A\nabla W_\varepsilon}{\nabla\xi}\,\dv
 \ge c_1\int_\Omega \xi W_\varepsilon^{1+1/\sigma}\,\dv .
\]
Indeed \(\mathcal A\) is bounded and the powers converge uniformly on the support of \(\xi\). This proves \eqref{eq:sub} without any assumption on the volume or the regularity of the critical set.
\end{proof}

\subsection{A normalized Sobolev inequality}
Fix \(x\) in the complete manifold \(M^n\) and \(r>0\). Put
\[
 B_j=B(x,jr)\quad(j>0),\qquad \dd\nu=|B_1|^{-1}\dv,
\]
where \(|D|\) denotes Riemannian volume. In this and the next subsection assume \(\Ric\ge-Kg\) and \(Kr^2\le1\). We keep \(\nu\) fixed on all smaller balls. For comparison, the local Sobolev inequality of Saloff-Coste \cite[Theorem 3.1]{SC} uses the exponent \(2n/(n-2)\) for \(n>2\) and allows a fixed dimension parameter greater than two when \(n=2\). We give a direct proof with exponent \(2+2/n\) in every dimension \(n\ge2\).

\begin{lemma}\label{lem:sob}
Let \(\chi=1+1/n\). There are dimensional constants \(C_D,C_S\ge1\) such that for every \(\varphi\in W^{1,2}_0(B_1)\) we have
\begin{equation}\label{eq:sob}
 \begin{split}
 &|B_2|\le C_D|B_1|,\\
 &\left(\int_{B_1}|\varphi|^{2\chi}\,\dd\nu\right)^{1/\chi}
 \le C_S\int_{B_1}\big(r^2|\nabla\varphi|^2+\varphi^2\big)\,\dd\nu .
 \end{split}
\end{equation}
\end{lemma}

\begin{proof}
\step{Step 1. Volume comparison and averages}
Put \(\kappa=\sqrt{K/(n-1)}\) and let \(S_\kappa(t)=\sinh(\kappa t)/\kappa\) if \(\kappa>0\), \(S_0(t)=t\). For \(0<t\le2r\) we have \(t\le S_\kappa(t)\le e^2t\). By Bishop--Gromov comparison, for \(y\in B_3\) and \(0<l\le L\le2r\),
\begin{equation}\label{eq:ratio4}
 \frac{|B(y,L)|}{|B(y,l)|}
 \le\frac{\int_0^L S_\kappa(t)^{n-1}\,\dd t}
          {\int_0^l S_\kappa(t)^{n-1}\,\dd t}
 \le C(n)(L/l)^n .
\end{equation}
In fact \(B(y,L)\subset B_5\), so the assumed curvature bound suffices. Taking \(y=x\), \(L=2r\) and \(l=r\) proves the first assertion.

Let \(\varphi\in C_0^\infty(B_1)\) and extend it by zero on \(M^n\). For \(0<\delta\le1\) put
\[
 D_y=B(y,\delta r),\qquad
 P_\delta\varphi(y)=\frac{1}{|D_y|}\int_{D_y}\varphi(z)\,\dv(z).
\]
If \(y\in B_1\), then \(B_1\subset B(y,2r)\), so \eqref{eq:ratio4} gives \(|D_y|\ge c(n)\delta^n|B_1|\). If \(y\in B_2\) and \(z\in D_y\), then \(z\in B_3\), \(D_y\subset B(z,2\delta r)\) and \(D_z\subset B(y,2\delta r)\). Applying \eqref{eq:ratio4} at both centers yields \(|D_y|\asymp|D_z|\) with dimensional constants. By Cauchy's inequality,
\begin{equation}\label{eq:averagehigh}
 \sup_{B_1}|P_\delta\varphi|
 \le C_*\delta^{-n/2}\|\varphi\|_{L^2(B_1,\nu)},\qquad C_*=C_*(n)\ge1 .
\end{equation}

\step{Step 2. Approximation by averages}
We claim that
\begin{equation}\label{eq:averagelow}
 \int_{B_1}|\varphi-P_\delta\varphi|^2\,\dd\nu
 \le C(n)\delta^2r^2\int_{B_1}|\nabla\varphi|^2\,\dd\nu .
\end{equation}
For almost every pair \(y,z\) let \(\gamma_{yz}\) be the unique minimizing geodesic from \(y\) to \(z\) with constant speed on \([0,1]\). If \(h\ge0\), \(y\in B_2\) and \(1/2\le t\le1\), then
\begin{equation}\label{eq:polar}
 \int_{D_y}h(\gamma_{yz}(t))\,\dv(z)
       \le C(n)\int_{D_y}h(w)\,\dv(w).
\end{equation}
Indeed, in polar coordinates \(z=\exp_y(l\theta)\) integrate over
\(0<l<\min\{\delta r,l_y(\theta)\}\), where \(l_y(\theta)\) is the cut time in direction \(\theta\). The cut locus has zero volume. For the polar volume density \(J_y\), volume element comparison gives
\[
 \frac{J_y(l,\theta)}{J_y(tl,\theta)}
 \le\left(\frac{S_\kappa(l)}{S_\kappa(tl)}\right)^{n-1}
 \le C(n)t^{1-n}.
\]
The change of variable \(l\mapsto tl\) gives one further factor \(t^{-1}\). The shortened radial interval lies in the original interval and \(t^{-n}\le2^n\). This proves \eqref{eq:polar}.

Put \(h=|\nabla\varphi|^2\). For \(z\in D_y\), integration along the geodesic and Cauchy's inequality yield
\[
 |\varphi(z)-\varphi(y)|^2
 \le\delta^2r^2\int_0^1h(\gamma_{yz}(t))\,\dd t.
\]
By Jensen's inequality, the left hand side of \eqref{eq:averagelow} is at most
\[
 \frac{\delta^2r^2}{|B_1|}\int_0^1 I(t)\,\dd t,\qquad
 I(t)=\int_{B_1}\frac{1}{|D_y|}\int_{D_y}
             h(\gamma_{yz}(t))\,\dv(z)\,\dv(y).
\]
For \(1/2\le t\le1\), apply \eqref{eq:polar} and enlarge the outer ball to \(B_2\). Fubini's theorem gives
\begin{align*}
 I(t)&\le C(n)\int_{B_2}\frac{1}{|D_y|}\int_{D_y} h(w)\,\dv(w)\,\dv(y)\\
 &= C(n)\int_{B_3} h(w)
        \left(\int_{B_2\cap D_w}\frac{\dv(y)}{|D_y|}\right)\dv(w)
 \le C(n)\int_{B_3}h\,\dv .
\end{align*}
Here \(|D_y|\asymp|D_w|\) on the domain of the inner integral. For \(0\le t<1/2\), interchange \(y,z\) first. Since \(z\in B_2\) and \(\gamma_{yz}(t)=\gamma_{zy}(1-t)\) for almost every pair in question,
\begin{align*}
 I(t)
 &=\int_{B_2}\int_{B_1\cap D_z}
     h(\gamma_{zy}(1-t))\,\frac{\dv(y)}{|D_y|}\,\dv(z)\\
 &\le C(n)\int_{B_2}\frac1{|D_z|}
       \int_{D_z}h(\gamma_{zy}(1-t))\,\dv(y)\,\dv(z).
\end{align*}
Now \(1-t\ge1/2\). The same polar coordinate estimate and integration over \(B_2\) give \(I(t)\le C(n)\int_{B_3}h\,\dv\). Since \(h=0\) outside \(B_1\), division by \(|B_1|\) gives \eqref{eq:averagelow}. 

\step{Step 3. End of the proof}
By homogeneity we may assume \(\int_{B_1}(\varphi^2+r^2|\nabla\varphi|^2)\,\dd\nu=1\). For \(L\ge L_0=2C_*\) choose \(\delta=(L_0/L)^{2/n}\). By \eqref{eq:averagehigh}, \(|P_\delta\varphi|\le L/2\) on \(B_1\). Thus, writing \(E_L=\{y\in B_1:|\varphi(y)|>L\}\), we deduce from \eqref{eq:averagelow} that
\begin{equation}\label{eq:level4}
 \nu(E_L)\le\frac{4}{L^2}\int_{B_1}|\varphi-P_\delta\varphi|^2\,\dd\nu
 \le C(n)L^{-2-4/n}.
\end{equation}
For \(L<L_0\) we use \(\nu(E_L)\le1\). Integrating the distribution function and using \(2\chi=2+2/n\) gives
\begin{align*}
 \int_{B_1}|\varphi|^{2\chi}\,\dd\nu
 &=2\chi\int_0^\infty L^{2\chi-1}\nu(E_L)\,\dd L\\
 &\le L_0^{2\chi}+C(n)\int_{L_0}^\infty L^{-1-2/n}\,\dd L
 \le C(n).
\end{align*}
In particular, when \(n=2\) we have \(\delta=L_0/L\), \(\nu(E_L)\le C L^{-4}\) for \(L\ge L_0\), and the last integral is \(\int_{L_0}^\infty L^{-2}\,\dd L\). This yields precisely
\[
 \left(\int_{B_1}|\varphi|^3\,\dd\nu\right)^{2/3}
 \le C\int_{B_1}\big(\varphi^2+r^2|\nabla\varphi|^2\big)\,\dd\nu .
\]
At exponent \(4\), \eqref{eq:level4} would give the divergent integral \(\int_{L_0}^\infty L^{-1}\,\dd L\). Raising the general estimate to the power \(1/\chi\) and restoring the normalization proves \eqref{eq:sob} for smooth functions. Applying it to differences in a smooth approximating sequence gives convergence in \(L^{2\chi}(B_1,\nu)\) and proves the result for \(W^{1,2}_0(B_1)\).
\end{proof}

\subsection{A local integral estimate}
\begin{lemma}\label{lem:local}
Let \(W\ge0\) belong to \(C(B_8)\cap W^{1,2}_{\loc}(B_8)\) and let \(\mathcal A\) be a measurable symmetric tensor satisfying \eqref{eq:elliptic} almost everywhere. Suppose \eqref{eq:sub} holds weakly in \(B_8\) with \(c_1>0\) and \(\sigma\ge1\). Under the geometric assumptions of Lemma~\ref{lem:sob},
\begin{equation}\label{eq:supW}
 \sup_{B_{1/2}} W\le C(n,m,c_1,\sigma)r^{-2\sigma}.
\end{equation}
\end{lemma}

\begin{proof}
The weak inequality extends to all nonnegative compactly supported \(W^{1,2}\) test functions in \(B_8\). In fact, by a nonnegative partition of unity and convolution in coordinate charts, we may approximate such a function in \(W^{1,2}\) by nonnegative smooth functions with support in a fixed compact subset of \(B_8\). On this set \(\mathcal A\nabla W\) is square integrable and \(W\) is bounded. All powers \(W^\alpha\) used as factors in the test functions below have \(\alpha\ge1\), so the Sobolev chain rule applies on each such compact set. We use local boundedness only to justify the tests.

\step{Step 1. The initial integral estimate}
Let \(0\le\eta\le1\) be one on \(B_1\), decrease linearly in the distance to \(x\) between radii \(r\) and \(3r/2\), and vanish beyond \(3r/2\). Thus \(\eta\) is compactly supported in \(B_2\) and \(|\nabla\eta|\le2/r\) a.e. Put
\[
 P=2+1/\sigma,\qquad j=4\sigma+2,\qquad
 I=\int_{B_2}\eta^j W^P\,\dv .
\]
We test \eqref{eq:sub} with \(\eta^jW\). For \(\xi=\eta^{j/2}\) the identity
\[
 \ip{\mathcal A\nabla W}{\nabla(\xi^2W)}
 =|\nabla(\xi W)|_{\mathcal A}^2-W^2|\nabla\xi|_{\mathcal A}^2
\]
gives
\begin{align*}
 c_1 I+\int_{B_2}|\nabla(\eta^{j/2}W)|_{\mathcal A}^2\,\dv
 &\le \frac{j^2}{4}\int_{B_2}\eta^{j-2}W^2|\nabla\eta|_{\mathcal A}^2\,\dv\\
 &\le a_+j^2r^{-2}\int_{B_2}\eta^{j-2}W^2\,\dv .
\end{align*}
The choice of \(j\) gives \((j-2)/j=2/P=2\sigma/(2\sigma+1)\). With \(C_E=a_+j^2/c_1\), Hölder's inequality yields
\begin{equation}\label{eq:start}
 I\le C_E r^{-2}\int_{B_2}(\eta^jW^P)^{2/P}\,\dv
 \le C_E r^{-2} I^{2/P}|B_2|^{1-2/P}.
\end{equation}
If \(I=0\), then \(W=0\) on \(B_1\) by continuity. Otherwise, division by \(I^{2/P}\) and \(1-2/P=1/(2\sigma+1)\) give
\[
 \int_{B_1}W^P\,\dv\le I\le (C_E r^{-2})^{2\sigma+1}|B_2| .
\]
Using \(\nu(B_1)=1\), \(|B_2|/|B_1|\le C_D\) and \((2\sigma+1)/P=\sigma\), we obtain
\begin{equation}\label{eq:L2}
 \|W\|_{L^2(B_1,\nu)}
 \le\|W\|_{L^P(B_1,\nu)}
 \le C_D^{1/P} C_E^\sigma r^{-2\sigma}.
\end{equation}

\step{Step 2. The energy estimate for powers}
For \(1/2\le t<s\le1\), let \(\eta\) be a Lipschitz function equal to one on \(B_t\), zero outside \(B_{(s+t)/2}\), with \(0\le\eta\le1\) and \(|\nabla\eta|\le2/[r(s-t)]\). Below, all integrals without an indicated domain are on \(B_1\) with respect to the fixed measure \(\dd\nu=|B_1|^{-1}\dv\).

For \(\beta\ge2\) put \(Z=W^{\beta/2}\) and write
\[
 E=\int\eta^2|\nabla Z|_{\mathcal A}^2\,\dd\nu,\qquad
 D=\int Z^2|\nabla\eta|_{\mathcal A}^2\,\dd\nu,\qquad
 B=\int\eta Z\ip{\mathcal A\nabla Z}{\nabla\eta}\,\dd\nu .
\]
Using \(\eta^2W^{\beta-1}\) in the inequality \(\Lop W\ge0\) gives
\begin{align*}
 0&\ge (\beta-1)\int\eta^2 W^{\beta-2}|\nabla W|_{\mathcal A}^2\,\dd\nu
       +2\int\eta W^{\beta-1}\ip{\mathcal A\nabla W}{\nabla\eta}\,\dd\nu\\
  &=\frac{4(\beta-1)}{\beta^2}E+\frac4\beta B .
\end{align*}
Here \(\nabla Z=(\beta/2)W^{\beta/2-1}\nabla W\), with \(Z=W\) and \(W^0=1\) for \(\beta=2\). Consequently \(B\le-(\beta-1)E/\beta\). Keeping this sign in the expansion of the square yields
\[
 \int|\nabla(\eta Z)|_{\mathcal A}^2\,\dd\nu
 =E+2B+D\le D-\frac{\beta-2}{\beta}E\le D .
\]
It follows that
\begin{equation}\label{eq:cacc}
 \int|\nabla(\eta W^{\beta/2})|^2\,\dd\nu
 \le\frac{a_+}{a_-}\int W^\beta|\nabla\eta|^2\,\dd\nu .
\end{equation}
The constant is independent of \(\beta\), including the initial value \(\beta=2\).

\step{Step 3. Moser iteration}
Since \(\eta Z\in W^{1,2}_0(B_1)\), Lemma~\ref{lem:sob} and \eqref{eq:cacc} imply
\begin{align*}
 \left(\int_{B_t}W^{\chi\beta}\,\dd\nu\right)^{1/\chi}
 &\le C_S\int_{B_s}\left(\frac{a_+}{a_-}r^2|\nabla\eta|^2+\eta^2\right)W^\beta\,\dd\nu\\
 &\le \frac{C_I}{(s-t)^2}\int_{B_s}W^\beta\,\dd\nu ,
\end{align*}
where \(C_I=C_S(1+4a_+/a_-)\). In the last line we used \(s-t\le1\) to include the term without derivatives. Raising both sides to the power \(1/\beta\), we have
\begin{equation}\label{eq:moser}
 \|W\|_{L^{\chi\beta}(B_t,\nu)}
 \le\left(\frac{C_I}{(s-t)^2}\right)^{1/\beta}
        \|W\|_{L^\beta(B_s,\nu)} .
\end{equation}

Set \(\beta_i=2\chi^i\) and \(s_i=(1+2^{-i})/2\) for \(i\ge0\). Since \(s_i-s_{i+1}=2^{-i-2}\), iteration of \eqref{eq:moser} gives
\[
 \|W\|_{L^{\beta_N}(B_{1/2},\nu)}
 \le\prod_{i=0}^{N-1}\big(C_I2^{2i+4}\big)^{1/\beta_i}
            \|W\|_{L^2(B_1,\nu)} .
\]
 Since \(\chi=1+1/n\),
\[
 \sum_{i=0}^\infty\frac1{\beta_i}=\frac{n+1}{2},\qquad
 \sum_{i=0}^\infty\frac{i}{\beta_i}=\frac{n(n+1)}{2}.
\]
Thus the product is at most \(C_I^{(n+1)/2}2^{(n+1)(n+2)}\). In dimension two, \(\beta_i=2(3/2)^i\) and this bound is \(2^{12}C_I^{3/2}\). As \(N\to\infty\) the norm on the fixed ball on the left tends to the essential supremum, which equals the supremum by continuity. Combining this with \eqref{eq:L2}, we obtain
\begin{equation}\label{eq:iterationconstant}
 \sup_{B_{1/2}}W\le
  2^{(n+1)(n+2)} C_I^{(n+1)/2} C_D^{1/P} C_E^\sigma r^{-2\sigma}.
\end{equation}
This proves \eqref{eq:supW}. In particular, the constant is independent of \(K,r,|B_1|\) and \(W\) under the restriction \(Kr^2\le1\).
\end{proof}

\subsection{Completion of the proofs}
We first record an estimate valid for each of the auxiliary functions in Proposition~\ref{prop:profile}.

\begin{proposition}\label{prop:F}
Let the assumptions of Theorem~\ref{th:main} hold, and let \(F\) be given by Proposition~\ref{prop:profile} with \(\tau\) as in \eqref{eq:tau}. Then
\begin{equation}\label{eq:estF}
 \sup_{B(x_0,5R/4)}F\le C(n,m,p,q,\tau)\Theta_R^2 .
\end{equation}
\end{proposition}

\begin{proof}
Fix \(x\in B(x_0,5R/4)\) and put \(r=1/(16\Theta_R)\). Then \(8r\le R/2\), so \(\overline{B(x,8r)}\subset B(x_0,2R)\), and \(Kr^2\le1/256\). By completeness the closed ball is compact. Lemma~\ref{lem:trunc} gives \eqref{eq:sub} throughout \(B(x,8r)\) for the function \(W\) in \eqref{eq:W}. Let \(C_L=C_L(n,m,c_1,\sigma)\) be the constant in \eqref{eq:supW}. At the center, Lemma~\ref{lem:local} implies
\begin{align*}
 F(x)^\sigma
 &\le (C_1K)^\sigma+W(x)
 \le (C_1K)^\sigma+C_L r^{-2\sigma}\\
 &\le\big(C_1^\sigma+256^\sigma C_L\big)\Theta_R^{2\sigma}.
\end{align*}
Here \(C_1,c_1,\sigma\) depend only on \(n,m,p,q,\tau\) and the choice of \(\phi\) is fixed by these indices. Taking the power \(1/\sigma\) and then the supremum over \(x\) proves \eqref{eq:estF}.
\end{proof}

\begin{proof}[Proof of Theorem~\ref{th:strong}]
If \(q>m-1\), choose \(\tau=2\) in Proposition~\ref{prop:F}. At any regular point
\[
 (1+z)\sqrt H=\frac{|\nabla u|}u+\frac{1}{a}u^p|\nabla u|^{q-m+1}.
\]
By \eqref{eq:extend} and \eqref{eq:estF}, the right hand side is bounded by \(C\Theta_R\). Both summands extend continuously by zero at a critical point of \(u\), which concludes the proof.
\end{proof}

\begin{proof}[Proof of Theorem~\ref{th:main}]
When \(q>0\), we may take \(\tau=2/m\) and use
\[
 F^{m/2}\asymp H^{m/2}(1+z)
   =\frac{|\nabla u|^m}{u^m}+\frac{1}{a}u^{p-m+1}|\nabla u|^q.
\]
The computation is on \(\Omr\). Both \(F^{m/2}\) and the sum on the right extend by zero to critical points because \(q>0\). The estimate now follows from Proposition~\ref{prop:F}.

Assume now \(q=0\). Here \(\tau=2/m\) gives \(2-\mu\tau=0\). We choose \(\tau=0\) instead and deduce
\begin{equation}\label{eq:grad0}
 |\nabla f|\le C\Theta_R\qquad\text{in } B(x_0,5R/4).
\end{equation}
Fix \(x\in B(x_0,R)\), take \(r=1/(16\Theta_R)\) and use \(B_j=B(x,jr)\) as above. For \(y\in B_2\), any minimizing geodesic from \(x\) to \(y\) lies in \(B(x_0,5R/4)\), since \(2r\le R/8\). Thus \eqref{eq:grad0} gives \(|f(y)-f(x)|\le2Cr\Theta_R\). In particular,
\[
 e^{-2C|\ell|r\Theta_R}u(x)^\ell\le u(y)^\ell
 \le e^{2C|\ell|r\Theta_R}u(x)^\ell .
\]
This comparison holds for either sign of \(\ell\), including \(\ell=0\).

Choose the cut-off \(\eta\) of Step 1 in Lemma~\ref{lem:local}. This Lipschitz test function is admissible in \eqref{eq:weaklog} by approximation, including when \(1<m<2\), since the continuous flux has norm \(|\nabla f|^{m-1}\). Dropping the nonnegative term involving \(aH^{m/2}\), we have
\begin{align*}
 c\,u(x)^\ell |B_1|
 &\le\int_{B_2}\eta u^\ell\,\dv
 \le\int_{B_2}|\nabla f|^{m-2}\ip{\nabla f}{\nabla\eta}\,\dv\\
 &\le C\Theta_R^{m-1}r^{-1}|B_2|.
\end{align*}
Since \(8r\le R/2\) and \(Kr^2\le1/256\), Lemma~\ref{lem:sob} gives \(|B_2|/|B_1|\le C_D(n)\). Division by \(|B_1|\) and \(r^{-1}=16\Theta_R\) yield \(u(x)^\ell\le C(n,m,p)\Theta_R^m\). Since \(\ell=p-m+1\) in this case, this is the desired bound for the second summand in \eqref{eq:mainest}. Combining it with \eqref{eq:grad0}, we finish the proof.
\end{proof}

\section{Some special cases and applications}\label{sec:applications}
\subsection{A direct Bernstein proof for the Laplacian}
Assume \(m=2\) and let the hypotheses of Theorem~\ref{th:main} hold. We give a proof of Proposition~\ref{prop:F} using maximum principle. Fix an admissible \(\tau\) in \eqref{eq:tau} and take the function \(\phi\) of Proposition~\ref{prop:profile}. In particular, when \(q>2\) and \(\ell>0\), we use Lemma~\ref{lem:cap} followed by the change of slope in Lemma~\ref{lem:tail}. The latter step ensures \(e^\phi\le C(1+z)^2\).

\step{Step 1. The differential inequality}
Here \(a=1\), \(\mathcal A=I\) and \(\Lop=\Delta\). On \(\Omr\) we have
\[
 \Delta f=-H(1+z),\qquad
 \nabla\Delta f=-H\big[(2+qz)\nabla t+\ell z\nabla f\big].
\]
Applying the Bochner formula to \(t=\frac12\log H\) gives
\begin{align*}
 \frac{\Delta t}{H}
 &=\frac{|\nabla^2 f|^2}{H^2}-2\frac{|\nabla t|^2}{H}
    +\frac{\ip{\nabla f}{\nabla\Delta f}}{H^2}+\frac{\Ric(e,e)}H\\
 &=|B|^2-h^2-(2+qz)h-\ell z+\frac{\Ric(e,e)}H .
\end{align*}
Indeed, the two contributions from \(|v|^2\) cancel in the notation of \eqref{eq:block}. Since \(\tr B=-(1+z+h)\) and \(G=2t+\phi(s)\), we have
\[
 |B|^2\ge\frac{(1+z+h)^2}{n-1},\qquad
 \frac{\Delta G}{b}=\Delta t-y\Delta f+\frac{\ddot\phi}{b}|\nabla s|^2 .
\]
Thus the calculation of Lemma~\ref{lem:G} and Proposition~\ref{prop:reduce} yields
\begin{equation}\label{eq:bernlocal}
 \Delta G\ge cH(1+z)^2-C|\nabla G|^2-CK
          \ge c'F-C|\nabla G|^2-CK .
\end{equation}
The term involving \(\nabla G\) is needed since the maximum will be taken after multiplication by a cut-off.

\step{Step 2. The cut-off and the cut locus (Calabi trick)}
Write \(r(x)=\dist(x_0,x)\). Fix a smooth nonincreasing function \(\theta\) on \([0,\infty)\) with values in \([0,1]\), equal to one on \([0,5/4]\) and zero on \([7/4,\infty)\). Set \(\zeta=\theta^2(r/R)\). At a smooth point of \(r\) where \(\zeta>0\),
\[
 \frac{|\nabla\zeta|^2}{\zeta}=\frac{4(\theta')^2}{R^2},\qquad
 \Delta\zeta=\frac{(\theta^2)''}{R^2}+\frac{(\theta^2)'}{R}\Delta r .
\]
All derivatives of the functions of one variable are evaluated at \(r/R\). On the annulus where these derivatives may be nonzero, Laplacian comparison gives
\(\Delta r\le(n-1)/r+\sqrt{(n-1)K}\). Since \((\theta^2)'\le0\), we obtain
\begin{equation}\label{eq:spatial}
 \frac{|\nabla\zeta|^2}{\zeta}\le C R^{-2},\qquad
 \Delta\zeta\ge-C(n)(R^{-2}+\sqrt K/R).
\end{equation}

Extend \(F\) by zero as in \eqref{eq:extend}. The continuous function \(\zeta F\) is supported in the compact ball \(\overline{B(x_0,7R/4)}\subset B(x_0,2R)\). If its maximum is zero, the assertion follows. Otherwise let \(x_1\) be a maximum point. Then \(x_1\in\Omr\), \(\zeta(x_1)>0\) and \(r(x_1)<7R/4\).

We construct a smooth function \(\widehat\zeta\) near \(x_1\) with
\[
 0<\widehat\zeta\le\zeta,\qquad
 \widehat\zeta(x_1)=\zeta(x_1),
\]
satisfying \eqref{eq:spatial} at \(x_1\). We may use \(\zeta\) itself if \(r(x_1)<5R/4\), since the cut-off is then locally constant, or if \(r\) is smooth at \(x_1\). In the remaining case put \(l=r(x_1)\ge5R/4\). Take a unit speed minimizing geodesic \(\gamma:[0,l]\to M^n\) from \(x_0\) to \(x_1\) and set
\[
 x_\delta=\gamma(\delta),\qquad
 r_\delta(x)=\delta+\dist(x_\delta,x),\qquad 0<\delta<R/8.
\]
The reversed segment from \(x_1\) to \(x_\delta\) remains minimizing beyond \(x_\delta\) up to \(x_0\). Thus its endpoints are not conjugate. Conjugacy is symmetric, and the segment from \(x_\delta\) to \(x_1\) is unique, since a second one would produce a corner in a minimizing curve from \(x_0\) to \(x_1\). Consequently \(r_\delta\) is smooth near \(x_1\).

By the triangle inequality \(r_\delta\ge r\), with equality at \(x_1\). Hence \(\widehat\zeta=\theta^2(r_\delta/R)\) has the required contact from below. The distance used for comparison at \(x_1\) is \(l-\delta>R\). Moreover \(B(x_\delta,l-\delta+R/8)\subset B(x_0,2R)\), so the assumed curvature bound suffices. The preceding calculation gives \eqref{eq:spatial} for \(\widehat\zeta\) at \(x_1\) with constants independent of \(\delta\).

\step{Step 3. End of the proof}
Since \(F\ge0\), \(\widehat\zeta F\) has a local maximum at \(x_1\), with the same value as \(\zeta F\). At this point \(\nabla G=-\nabla\widehat\zeta/\widehat\zeta\). Using \eqref{eq:bernlocal} we find
\begin{align*}
 0&\ge\frac{\Delta(\widehat\zeta F)}{F}
 =\widehat\zeta\Delta G+\Delta\widehat\zeta
       -\frac{|\nabla\widehat\zeta|^2}{\widehat\zeta}\\
 &\ge c'\widehat\zeta F-CK\widehat\zeta+\Delta\widehat\zeta
       -(C+1)\frac{|\nabla\widehat\zeta|^2}{\widehat\zeta}.
\end{align*}
By \eqref{eq:spatial} and \(2\sqrt K/R\le K+R^{-2}\),
\[
 \sup_{B(x_0,5R/4)} F\le(\zeta F)(x_1)
 =(\widehat\zeta F)(x_1)\le C(R^{-2}+K).
\]
This proves \eqref{eq:estF}.

For \(0<q\le1\) choose \(\tau=1\). Then \(2-\mu\tau=q>0\) and \(F\asymp H+u^{p-1}|\nabla u|^q\). For \(q>1\) choose \(\tau=2\). Now \(2-\mu\tau=2(q-1)>0\) and
\[
 F^{1/2}\asymp |\nabla\log u|+u^p|\nabla u|^{q-1}.
\]
This gives both estimates by Remark~\ref{rem:edge}. If \(q=0\), choose \(\tau=0\) to obtain \(|\nabla f|\le C\Theta_R\) on \(B(x_0,5R/4)\). To recover the source term, fix \(x\in B(x_0,R)\) and put \(r_*=1/(16\Theta_R)\). Integrating the gradient estimate along minimizing segments from \(x\) gives \(u(y)^{p-1}\asymp u(x)^{p-1}\) on \(B(x,2r_*)\). Test \(-\Delta f=H+u^{p-1}\) with a nonnegative cut-off equal to one on \(B(x,r_*)\), supported in \(B(x,2r_*)\), with gradient bounded by \(2/r_*\). As in the proof of Theorem~\ref{th:main}, this gives
\[
 u(x)^{p-1}\le C\Theta_R r_*^{-1}
 \frac{|B(x,2r_*)|}{|B(x,r_*)|}\le C\Theta_R^2
\]
by volume comparison. Thus no iteration is required in any of these cases.

\subsection{The natural growth case}
When \(q=m\), an increasing change of the dependent variable provides another proof of Theorem~\ref{th:strong}. See Bidaut-Véron \cite{BV} and the discussion in Lu--Zhu \cite{LuZhu} for \(p>-1\), and Wu, Yan and Zhu \cite{WYZ1} for the transformation covering all real \(p\). We include the quantitative comparison for all \(p\in\R\), since in this case it is possible to obtain the logarithmic gradient and the quotient estimate at the same time.

\begin{proposition}\label{prop:natural}
Let \(u\) be a positive \(C^1_{\loc}\) weak solution of \eqref{eq:main} in \(\Omega\) with \(q=m\). For \(s>0\) put
\[
 P(s)=\frac1a\int_1^s t^p\,\dd t,\qquad
 \Phi(s)=\int_0^s e^{P(v)}\,\dd v,\qquad a=m-1.
\]
Then \(\Phi(u)\) is a positive \(m\)-harmonic function and
\begin{equation}\label{eq:transform}
 (1+u^{p+1})|\nabla\log u|\le C(m,p)|\nabla\log\Phi(u)|.
\end{equation}
\end{proposition}

\begin{proof}
Since \(P\) is increasing, \(0<\Phi(s)\le s e^{P(s)}\). In particular the integral at zero converges for every real \(p\), including \(p\le-1\). We have
\[
 \Phi'(s)=e^{P(s)}>0,\qquad a\Phi''(s)=s^p\Phi'(s).
\]
Put \(w=\Phi(u)\). The flux satisfies
\[
 |\nabla w|^{m-2}\nabla w
   =\Phi'(u)^a|\nabla u|^{m-2}\nabla u
\]
also at a critical point, where both sides are understood to be zero. For \(\eta\in C^\infty_0(\Omega)\), the range of \(u\) on \(\operatorname{supp}\eta\) is a compact subset of \((0,\infty)\). Hence \(\Phi'(u)^a\eta\) is an admissible \(C^1\) test function in \eqref{eq:weak}. Since
\[
 \nabla(\Phi'(u)^a\eta)=\Phi'(u)^a\nabla\eta
           +a\Phi'(u)^{a-1}\Phi''(u)\eta\nabla u,
\]
we get
\begin{align*}
 \int_\Omega|\nabla w|^{m-2}\ip{\nabla w}{\nabla\eta}\,\dv
 &=\int_\Omega\Phi'(u)^{a-1}
     \big[u^p\Phi'(u)-a\Phi''(u)\big]|\nabla u|^m\eta\,\dv\\
 &=0 .
\end{align*}
This proves the first assertion even for \(1<m<2\).

To compare the logarithmic gradients, differentiate \(s\Phi'(s)\) and integrate from \(\varepsilon\) to \(s\). Since \(0<\Phi'(\varepsilon)\le\Phi'(s)\) for \(0<\varepsilon<s\), the boundary term \(\varepsilon\Phi'(\varepsilon)\) tends to zero. Thus
\begin{equation}\label{eq:naturalidentity}
 s\Phi'(s)=\Phi(s)+\frac1a\int_0^s v^{p+1}\Phi'(v)\,\dd v .
\end{equation}
The integrand is nonnegative, so the identity also proves convergence of this last integral when \(p<-1\).

If \(p\le-1\), the integral is at least \(s^{p+1}\Phi(s)\). If \(p>-1\), convexity and \(\Phi(0)=0\) give \(\Phi(v)\le(v/s)\Phi(s)\) for \(0\le v\le s\). Integration by parts then yields
\begin{align*}
 \int_0^s v^{p+1}\Phi'(v)\,\dd v
 &=s^{p+1}\Phi(s)-(p+1)\int_0^s v^p\Phi(v)\,\dd v\\
 &\ge s^{p+1}\Phi(s)-\frac{p+1}{p+2}s^{p+1}\Phi(s)
 =\frac{s^{p+1}}{p+2}\Phi(s).
\end{align*}
Here the same bound for \(\Phi(v)\) makes the lower boundary term zero. Consequently,
\[
 \frac{s\Phi'(s)}{\Phi(s)}
 \ge 1+\frac{s^{p+1}}{a\max\{1,p+2\}} .
\]
Combining this inequality with
\[
 \nabla\log w=\frac{u\Phi'(u)}{\Phi(u)}\nabla\log u
\]
gives \eqref{eq:transform} with \(C(m,p)=\max\{1,a\max\{1,p+2\}\}\). For \(p=-1\) we have \(P(s)=a^{-1}\log s\), \(\Phi(s)=(a/m)s^{m/a}\) and \(s\Phi'(s)/\Phi(s)=m/a\).
\end{proof}

We recall how to obtain the logarithmic gradient estimate for \(w=\Phi(u)\) under the curvature assumption on \(B(x_0,2R)\) alone. See Wang and Zhang \cite{WZ} for the estimate for positive \(m\)-harmonic functions. Set \(f=\log w\), \(H=|\nabla f|^2\). Testing the weak equation of \(w\) with \(w^{-a}\eta\) gives \(\Delta_m f=-aH^{m/2}\). On \(\{H>0\}\) the function \(w\) is smooth by the argument of Subsection~\ref{sub:regular}. Form \(\mathcal A,\Lop\) and \(h\) using this \(f\). The proof of Lemma~\ref{lem:t} applies with \(X=1\) and \(\nabla X=0\), without introducing \(\log z\). Thus for \(G=\log H=2t\),
\[
 \frac{\Lop G}{2aH}
 \ge d+(2d-m)h+(d-a)h^2-\frac{K}{aH}
 \ge\frac d2-Dh^2-\frac{K}{aH},
\]
where \(D=a-d+(2d-m)^2/(2d)\ge0\). As \(4Hh^2\le|\nabla G|^2\), it follows that
\[
 \Lop G\ge adH-\tfrac12 aD|\nabla G|^2-2K .
\]
The function \(H\) is continuous and zero on the critical set of \(w\). Hence the proof of Lemma~\ref{lem:trunc} with \(F=H\), followed by Lemma~\ref{lem:local} on the balls used in Proposition~\ref{prop:F}, gives
\[
 \sup_{B(x_0,R)}|\nabla\log w|\le C(n,m)\Theta_R .
\]
By \eqref{eq:transform} and \(q=m\),
\[
 |\nabla\log u|+u^p|\nabla u|
   =(1+u^{p+1})|\nabla\log u|\le C(m,p)|\nabla\log w|.
\]
This proves \eqref{eq:strong} in the natural growth case.

\section*{Acknowledgments}
\phantomsection\addcontentsline{toc}{section}{Acknowledgments}

The author is supported by the General Program of Basic Scientific Research in Institutions of Higher Education of Jiangsu Province (Grant No. 25KJB110002) and the National Natural Science Foundation of China (Grant No. 12526552, 12601377).

\section*{Declaration on the use of AI}
\phantomsection\addcontentsline{toc}{section}{Declaration on the use of generative AI}
We used ChatGPT to assist in developing our original proof for the case \(m=2\), which covers the full subcritical regime (in Section \ref{sec:applications}). The discovery of the auxiliary function for the general case \(m>1\) is due to it. The author takes full responsibility for the content.

\ifbyline
\par\vspace{20pt}
\noindent\textbf{\runningauthor}\par
\noindent\authoraddress.\quad\href{mailto:\authoremail}{\authoremail}
\fi
\end{document}